\documentclass[11pt]{article}
\usepackage[margin=1.07in]{geometry}
\usepackage{amsmath,amssymb,amsthm,mathtools}
\usepackage[T1]{fontenc}
\IfFileExists{lmodern.sty}{\usepackage{lmodern}}{}
\IfFileExists{microtype.sty}{\usepackage{microtype}}{}
\usepackage{xcolor}
\usepackage[colorlinks=true,linkcolor=blue!42!black,citecolor=blue!42!black,urlcolor=blue!42!black]{hyperref}
\hypersetup{pdftitle={Arithmetic descent for matrix embeddings and sections of prescribed rank},pdfauthor={Andrei V. Ershov},pdfsubject={Matrix nerves, Frobenius descent, primewise decomposition of twists, and the cyclotomic determinant}}
\allowdisplaybreaks[2]
\newtheorem{theorem}{Theorem}[section]
\newtheorem{proposition}[theorem]{Proposition}
\newtheorem{lemma}[theorem]{Lemma}
\newtheorem{corollary}[theorem]{Corollary}
\theoremstyle{definition}\newtheorem{definition}[theorem]{Definition}
\newtheorem{example}[theorem]{Example}
\theoremstyle{remark}\newtheorem{remark}[theorem]{Remark}
\newcommand{\TwAt}[1]{\mathsf{Tw}^{\mathrm{ar}}_{#1}}
\newcommand{\UnitTw}{\TwAt{p}}
\newcommand{\glone}{\mathrm{gl}_1}
\newcommand{\Wadd}{W_{\mathrm{add}}}
\newcommand{\Wmult}{W_{\mathrm{mult}}}

\newcommand{\Q}{\mathbb Q}\newcommand{\fl}{\mathrm{fppf}}\newcommand{\disc}{\mathrm{disc}}
\newcommand{\F}{\mathbb F}\newcommand{\Z}{\mathbb Z}\newcommand{\C}{\mathbb C}
\newcommand{\Oc}{\mathcal O}\newcommand{\catC}{\mathcal C}\newcommand{\catE}{\mathsf C^{\mathrm{alg}}}
\newcommand{\et}{\mathrm{\acute et}}\newcommand{\cts}{\mathrm{cts}}
\newcommand{\Gm}{\mathbb G_m}\newcommand{\GL}{\mathrm{GL}}\newcommand{\PGL}{\mathrm{PGL}}\newcommand{\SL}{\mathrm{SL}}
\newcommand{\KU}{\mathrm{KU}}\newcommand{\ku}{\mathrm{ku}}\newcommand{\id}{\mathrm{id}}
\newcommand{\LAB}{\mathsf{LAB}^{\mathrm{ar}}_{p,l}}\newcommand{\PP}{\mathcal P}
\newcommand{\base}{\operatorname{Spec}}\newcommand{\het}{\widehat\Pi^{\et}_\infty}\newcommand{\hquot}{\mathbin{/\mkern-6mu/}}
\DeclareMathOperator{\Aut}{Aut}\DeclareMathOperator{\End}{End}\DeclareMathOperator{\Hom}{Hom}\DeclareMathOperator{\Map}{Map}\DeclareMathOperator{\Pic}{Pic}\DeclareMathOperator{\Br}{Br}\DeclareMathOperator{\Fr}{Fr}\DeclareMathOperator{\Tot}{Tot}\DeclareMathOperator{\fib}{hofib}\DeclareMathOperator*{\holim}{holim}\DeclareMathOperator*{\hocolim}{hocolim}
\newcommand{\Az}{\mathsf{Az}}
\newcommand{\Sh}{\operatorname{Sh}}
\newcommand{\evmat}{\operatorname{ev}}
\newcommand{\BarN}{\mathcal N}
\newcommand{\Res}{\operatorname{res}}
\title{Arithmetic descent for matrix embeddings\\and sections of prescribed rank}
\author{Andrei V. Ershov}\date{Expanded revision \enspace$\cdot$\enspace 27 December 2026}
\begin{document}\maketitle
\begin{abstract}
An embedding of matrix algebras determines a multiplicity space $W$ and an evaluation $V\otimes W\cong V'$. For a field $F$ and coprime integers $\nu\ge1$, $l\ge2$, the ordinary nerve of embeddings of split matrices of sizes $\nu l^n$ models $K(F)[1/l]$-lines with structure group in the identity component and a section of rank $\nu$. Over $\F_Q$ its homotopy groups in degrees $2j-1$ and $2j$ are cyclic of order $\gcd(\nu,Q^j-1)$ for $j\ge1$.

At prime rank $p\nmid Ql$, geometric \'etale realization gives the rank-section space for $p$-complete complex $K$-theory, with Frobenius acting by $\psi^Q$. Rational points identify the ordinary nerve with the space of coherent arithmetic sections. After forgetting the section the comparison realizes $p$-completion. Varying $p$ recovers the twist space $B(\GL_1(K(\F_Q)[1/l])_1)$ as a product of arithmetic twist spaces. This decomposition lifts to spectra of units.

We construct coherent sections from algebraic matrix data. On a smooth projective geometrically connected curve $C$ over $\F_Q$, the components of the section space are $\Pic(C)/p$ and each has a matrix representative. For a field or ring of integers $\Lambda$, the determinant identifies the fundamental group of the discrete nerve with $H^1_{\fl}(\Lambda,\mu_\nu)$. Over $\Z[\zeta_p]$ for odd $p$, the primary classes classify degree-$p$ Azumaya algebras. At $p=37$ there are $37$ such classes and the fundamental group is $(\Z/37)^{19}$.
\end{abstract}
\setcounter{tocdepth}{1}
\begingroup\small
\makeatletter
\renewcommand*\l@section[2]{\addvspace{2.4pt}\@dottedtocline{1}{0em}{2.15em}{#1}{#2}}
\makeatother
\tableofcontents
\endgroup\clearpage
\section{Introduction}
Fix a finite field $k=\F_q$, an integer $l\ge2$, and a prime $p\nmid lq$. The Brauer class of an algebra bundle can vanish while the determinant of a splitting bundle obstructs an embedding into a trivial matrix algebra of prescribed size. Consider $E=\Oc(1)\oplus\Oc^{p-1}$ on $\mathbb P^1_k$. Its endomorphism algebra is split in the Brauer group. If it embeds unitally in the trivial algebra of size $pl^n$, the trivial vector bundle of that rank is an $\End(E)$-module. Matrix Morita equivalence expresses the module as $E\otimes W$ with $\operatorname{rk}W=l^n$. Its degree would satisfy
\[
                   0=l^n+p\deg W.
\]
This is impossible. The same argument works after passing to an algebraic closure. The obstruction retains the matrix size through the determinant modulo $p$. On a curve of positive genus the field of definition can contribute further obstructions with degree zero.

A lax algebra bundle (LAB) on a cover assigns matrix algebra bundles to intersections and unital embeddings to inclusions of index sets. An overlap can have larger matrix size than either patch. The topological theory explains this flexibility using the category $\catC_{p,l}$ of complex matrix algebras $M_{pl^n}$ and unital $*$-embeddings. Its classifying space records strings of embeddings and their continuous families. In the groupoid completion, each embedding gives a path. This paper studies the arithmetic analogue of that completed homotopy type. Over an algebraic variety the finite-dimensional models use algebra embeddings and the \'etale topology.

The arithmetic comparison has two requirements. The action on the individual embedding spaces must respect composition. An operation on twists must also transport the section that records the prescribed matrix size. Both requirements can be checked on a single piece of linear algebra. An embedding $f$ has a multiplicity bundle $W_f$. The evaluation isomorphism $V\otimes W_f\cong V'$ supplies a path in a space of $K$-theory classes. For composable embeddings the tensor product of the two multiplicity bundles identifies with the multiplicity bundle of the composite, compatibly with this path. Section~\ref{sec:geometry} constructs these isomorphisms over $\Z$. Section~\ref{sec:comparison} uses them to compare the entire nerve and its forgetful map after \'etale realization.

To define arithmetic LABs we retain the finite Postnikov stages of the geometric space, with their continuous Galois actions. A section on a variety must take account of the action on the variety as well as that on the coefficients. Theorem~\ref{thm:descent} gives descent for these sections. A further question is how to obtain a section from matrices specified over the original scheme. Theorem~\ref{thm:evaluation} identifies the space of maps from the algebraic nerve to the arithmetic theory with a space of Frobenius-equivariant maps. The geometric comparison selects a map in this space. It respects composition, changes of trivialization and all the truncation maps. For example, a degree-$p$ Azumaya algebra defines a section at every stage. Its first invariant is the signed lifting class of its projective frames. For $\End(E)$ this is precisely the Kummer class of $\det E$. On a smooth projective geometrically connected curve $C$ the invariant gives a bijection on coherent components with $\Pic(C)/p$, and the algebras $\End(L\oplus\Oc_C^{p-1})$ realize all of them.

Proposition~\ref{prop:strict} also associates a coherent section to a strict diagram on intersections of opens or on the face diagram of an \'etale hypercover. The face diagram allows the matrix degree to increase on overlaps. This direction of the comparison uses only descent and the algebraic nerve. A converse for arbitrary varieties would require a strictification theorem.

\paragraph{The finite-field comparison.}
Write $Z$ for the space of $p$-complete complex $K$-theory lines with structure group reduced to the identity component and a section of rank $p$. For ease of notation we use $T^{h u}$ for the homotopy equalizer of the identity and an automorphism $u$ of a space $T$. Our main comparison over a finite extension $F=\F_Q$ of $k$ is
\[
  B\catC^{\disc}_{p,l}(F)\ \xrightarrow{\ \simeq\ }\ \LAB(F)
               \ \simeq\ Z^{h\psi^Q}.
\]
The left side is the ordinary nerve formed after taking rational points. A string of actual embeddings determines a geometric string fixed by Frobenius, which defines the first map. Theorems~\ref{thm:field} and~\ref{thm:points} identify the maps in this display. For example, at rank $3$ over $\F_2$ with $l=5$, this nerve is $2$-connected and its integral third homology is $\Z/3$. Every determinant loop vanishes in that example.

Theorem~\ref{thm:discrete-rank} supplies the algebraic model. For any field $F$ and integer $\nu\ge1$ prime to $l$, the nerve of prescribed rank $\nu$ models the homotopy quotient of the rank-$\nu$ component of $K(F)[1/l]$ by the multiplicative units of rank one. Tensoring by a multiplicity space implements their action. Ordinary stable linear groups and their plus-constructions enter the proof. The resulting matrix nerve already has abelian fundamental group. Over $\F_Q$ its positive homotopy groups are determined by $\gcd(\nu,Q^j-1)$ (Corollary~\ref{cor:finite-discrete}). At prime rank $p\nmid Ql$, the comparison for pairs is a weak equivalence, while the comparison of the underlying spaces of twists realizes $p$-completion (Corollary~\ref{cor:unit-completion}). Example~\ref{ex:restriction} shows that even adjacent homotopy groups of the same order can behave differently under field extension.

\paragraph{What remains after forgetting the section.}
The prescribed prime occurs in the rank of the section. Once the section is forgotten, the algebraic source of the comparison is independent of that prime. Write $BU(S)=B(\GL_1(S)_1)$ for the delooping of the identity component of the multiplicative units of a ring spectrum $S$. For $F=\F_Q$, Theorem~\ref{thm:primewise} gives a natural equivalence
\[
     BU(K(F)[1/l])\ \xrightarrow{\ \simeq\ }\
              \prod_{\substack{r\ {\rm prime}\\r\nmid Ql}}\TwAt{r}(F).
\]
Here $\TwAt{r}(F)$ is the arithmetic twist space for $r$-complete complex $K$-theory. The projection from pairs of rank $p$ is supported on the $p$-factor. The decomposition of the base lifts to the spectra of units with the rank group removed and one suspension applied. For instance, over $\F_7$ with $l=5$, the group in degree two on the left has order six. Its two factors of orders two and three are seen at ranks two and three, respectively.

Quillen's calculation determines the orders of the groups in this product. To identify the maps, we give two arguments. The first uses the projections from pairs to detect elements of order $p$ in every degree in which they occur. The second compares the coefficient spectra before and after Frobenius descent, keeping the additive and multiplicative structures separate.

\paragraph{The integral determinant.}
Taking the determinant of the evaluation supplies a second construction, defined over $\Z$. To see the arithmetic issue, let $\Lambda=\Z[\zeta_{37}]$ and choose an ideal $I$ generating its class group. The degree-$37$ algebras $\End_\Lambda(\Lambda^{36}\oplus I^a)$, $0\le a<37$, become ordinary matrix algebras over every local ring. Over $\Lambda$ they give $37$ distinct algebra isomorphism classes. The same ideal can specify a loop based at the standard algebra once a generator of $I^{37}$ is chosen. Theorems~\ref{thm:integralloops} and~\ref{thm:cyclo} explain the additional unit information in that choice.

\paragraph{The classifying spaces.}
We use three spaces whose points answer different questions. The completed space $\LAB(X)$ classifies coherent data over a finite-field scheme. The ordinary nerve $B\catC^{\disc}_{\nu,l}(\Lambda)$ uses the embeddings of split matrices over the ring $\Lambda$ as discrete sets of arrows. Its standard embeddings connect all its objects. The section space
\[
          \mathcal D_\nu(S)=\Gamma(S_{\fl},B^2\mu_\nu)
\]
records the first determinant invariant. Here $\mu_\nu$ is the group scheme of $\nu$-th roots of unity and $B^2$ denotes its second delooping. For an affine base the normalized determinant defines a map from the discrete nerve to this section space (Section~\ref{sec:primary}). For $\nu=p$ invertible over $\F_q$ it also gives the first nontrivial Postnikov stage of the completed geometric theory. This explains how the same invariant can measure components on curves and loops over rings. The higher stages over mixed-characteristic integer rings are a further problem.

\paragraph{Relation to topological twists.}
The companion manuscript \cite{companion} identifies the complex matrix nerve with $B\Aut(M_p\otimes M_{l^\infty})$ and classifies strict LABs on finite CW complexes. Proposition~\ref{prop:rankcheck} constructs the map from the complex matrix nerve to the rank-section space and proves that it is an equivalence. The arithmetic proofs use the rank-section construction directly. Their interpretation in terms of UHF bundles and strict topological LABs uses the companion results. Dadarlat and Pennig already realize a prescribed matrix amplification of a strongly self-absorbing algebra as a projection corner. For $A=M_{l^\infty}$ their criterion uses a fiber class in $pK_0(A)^\times_+$ \cite[Cor.~2.9]{DP}. They also describe torsion orientable twists using matrix amplifications of varying sizes. Our arithmetic construction uses the embeddings themselves. Their evaluation matrices can be transported by Frobenius or taken over a ring of integers, where their determinant retains an ideal class. The computations of Quillen and the classical theory of cyclotomic class groups enter as arithmetic inputs.

\section{The fixed-size topological model}\label{sec:top}
Fix $d_n=pl^n$, $A=M_{l^\infty}$, $D=M_p(\C)\otimes A$ and $R_0=\KU[1/l]$. Write $R=\KU^\wedge_p$ for the coefficient spectrum. Integral coefficient rings in Sections~\ref{sec:discrete}--\ref{sec:cyclo} will be denoted by $\Lambda$. For either ring spectrum $S$ let
\[
 Y_a(S)=(\Omega^\infty S)_a,\qquad U(S)=\GL_1(S)_1,\qquad
 \PP_a(S)=Y_a(S)\hquot U(S).
\]
The subscripts refer to components in $\pi_0 S$. The homotopy quotient uses multiplication. It classifies a line equivalent fiberwise to $S$, with structure group reduced to the component of $1$, together with a section of rank $a$. One sees this by choosing a trivialization of the line. The section becomes a point of $Y_a(S)$, and changing the trivialization acts by $U(S)$. Projection to $BU(S)$ forgets the section. All homotopy limits, fibers, quotients and realizations used below are derived.

Proposition~\ref{prop:rankcheck} below proves the rank-section comparison
\begin{equation}\label{eq:input}
       |N\catC_{p,l}|\longrightarrow \PP_p(R_0).
\end{equation}
It assigns to $M_{d_n}$ its operator $K$-theory line localized at $l$, with the scalar inclusion as section. In the Morita coordinate of a minimal projection the unit has rank $d_n$. Multiplying that coordinate by $l^{-n}$ gives rank $p$. The companion manuscript \cite{companion} identifies the source with $B\Aut(D)$ in the point-norm topology. This is where the operator algebra enters the arithmetic theory.

\begin{lemma}\label{lem:orbit}
Write $Z=\PP_p(R)$, based at the constant section $p$. The coefficient map $\PP_p(R_0)\to Z$ is a weak equivalence. The space $Z$ is simply connected and $p$-complete. Moreover
\[
 \pi_{2j}Z=\F_p,\qquad \pi_{2j-1}Z=0\quad(j\ge1),\qquad
 \Omega Z\simeq\fib(p:BU^\wedge_p\to BU^\wedge_p)
\]
as pointed spaces. On $\pi_{2j}Z$ the operation induced by $\psi^q$ is multiplication by $q^j$.
\end{lemma}
\begin{proof}
In the fiber sequence $Y_p(S)\to\PP_p(S)\to BU(S)$ the looped boundary is the orbit map $U(S)\to Y_p(S)$, $u\mapsto pu$. Additively translating the basepoints by $-1$ and $-p$ identifies this map with multiplication by $p$ on the rank-zero component. For $S=R$ the latter is $BU^\wedge_p$. For both $S=R_0$ and $S=R$, Bott periodicity gives $\pi_{2j}S=\pi_0 S$ and $\pi_{2j-1}S=0$. The long exact sequence gives the cokernel of $p$ in positive even degree and its kernel in odd degree, with $\pi_1=0$ also following from connectedness of $U(S)$ and simple connectivity of $Y_p(S)$. The map $\Z[1/l]\to\Z_p$ induces an isomorphism on these cokernels. The spaces have the same homotopy type by Whitehead's theorem. They are simply connected with finite $p$-groups in each positive degree, hence $p$-complete by their Postnikov towers. The operation $\psi^q$ fixes ranks and sends the Bott class $\beta$ to $q\beta$, so acts by $q^j$ on the cokernel in degree $2j$. The homotopy fiber of the orbit map is $\Omega\PP_p(S)$, giving the loop formula. This use of additive translation asserts an equivalence of the underlying pointed spaces.\end{proof}

\section{The algebraic embedding category and its frames}\label{sec:geometry}
Over a base scheme $S$ use the free column modules $V_n=\Oc_S^{d_n}$. The object labels of $\catE_{p,l,S}$ are the nonnegative integers. For $n\le m$ its arrow scheme parametrizes unital $\Oc$-algebra maps $f:\End(V_n)\to\End(V_m)$, after arbitrary base change to an $S$-scheme. Fiberwise these are injective. We use the empty scheme for $n>m$. Composition is ordinary composition. There is no involution on the algebraic side.

\begin{lemma}[Multiplicity and evaluation]\label{lem:mult}
Over the arrow scheme, $W_f=\Hom_{\End(V_n)}(V_n,V_m)$ is locally free of rank $t=l^{m-n}$. Evaluation $e_f:V_n\otimes W_f\to V_m$ is an isomorphism. For successive arrows $f,g$ there is a natural isomorphism $c_{f,g}:W_f\otimes W_g\to W_{gf}$ such that
\begin{equation}\label{eq:evaluation}
 e_{gf}(1\otimes c_{f,g})=e_g(e_f\otimes1).
\end{equation}
These isomorphisms commute with base change and are associative and unital.
\end{lemma}
\begin{proof}
Put $a=d_n$, $b=d_m$. The module $W_f$ identifies with the summand $f(e_{11})V_m$ by taking the value on the first standard column. Its $a$ translates $f(e_{i1})f(e_{11})V_m$ are isomorphic summands with direct sum $V_m$. Each has rank $b/a$. In these coordinates evaluation sends the $i$-th column tensored with $w$ to $f(e_{i1})w$. The inverse is given by the components $f(e_{1i})$. For $a'\in W_f$ and $b'\in W_g$ define $c_{f,g}(a'\otimes b')=b'\circ a'$. Applying the two evaluation isomorphisms to $V_n\otimes W_f\otimes W_g$ proves that $c_{f,g}$ is invertible. Both sides of \eqref{eq:evaluation} take $v\otimes a'\otimes b'$ to $b'(a'(v))$. On any longer chain the two sides of every associativity diagram evaluate to the same iterated composite. The identity map spans the multiplicity line of an identity arrow. The summand and all the displayed formulas commute with base change.\end{proof}

A frame of $W_f$ is an isomorphism $B:V_n\otimes\Oc^t\cong V_m$ intertwining the standard embedding and $f$. Changing frame on the right multiplies $B$ by $I_a\otimes h$ for $h\in\GL_t$. Hence the arrow scheme is
\begin{equation}\label{eq:frame}
 E_{a,t}=\GL_{at}/(I_a\otimes\GL_t).
\end{equation}
For representability one can first impose the unital matrix-unit relations as polynomial equations on $a^2$ matrices of size $at$. The preceding frame construction gives a Zariski locally trivial $\GL_t$-torsor over that scheme and identifies its quotient as in \eqref{eq:frame}. Over $\C$ the inclusion of compact frames $U(at)/(I_a\otimes U(t))\hookrightarrow E_{a,t}(\C)$ is a homotopy equivalence by the two principal bundle sequences and polar decomposition for the groups. The inclusion respects composition because composition of unitary frames is unitary.

\begin{proposition}[The cyclotomic cover of a frame space]\label{prop:cover}
For $a,t\ge1$ the map
\[
 \SL_{at}/(I_a\otimes\SL_t)\longrightarrow E_{a,t}
\]
over $\Q$ is geometrically the universal cover. Its group scheme of deck transformations is $\mu_a$.
\end{proposition}
\begin{proof}
The group $\SL_{at}$ acts transitively locally in the flat topology. Indeed, the determinant of a frame can be made one by a change of multiplicity frame after taking an $a$-th root of a unit. The stabilizer consists of $I_a\otimes h$ with $(\det h)^a=1$. Dividing by $I_a\otimes\SL_t$ gives $\mu_a$, which is finite étale here. Over $\C$ the covering space has the homotopy type of $SU(at)/(I_a\otimes SU(t))$. It is simply connected by the homotopy exact sequence, since the larger group is simply connected and the stabilizer is connected. Comparison of finite covers gives the geometric assertion \cite{AM,BD}.
\end{proof}
The Galois action on the deck transformations is the cyclotomic character modulo $a$, independently of $t$. The field $\Q(\zeta_a)$ is the smallest field over $\Q$ over which every geometric deck transformation is defined. The cover itself is already defined over $\Q$. For $t=1$ this is the cover $\SL_a\to\PGL_a$. Section~\ref{sec:primary} explains how the same determinant behaves on a string of embeddings.

\begin{proposition}[A simultaneous resolution]\label{prop:frames}
The full nerve admits a bisimplicial resolution over $\Z$ whose pieces at fixed object labels are products of general linear groups. On it exterior tensor product of multiplicities and the evaluations in \eqref{eq:evaluation} are algebraic.
\end{proposition}
\begin{proof}
Use the \v Cech nerve of the frame torsor for every arrow. In resolution degree $s$ the piece for one arrow is $\GL_{at}\times\GL_t^s$. Take the product of these pieces for a string. If consecutive frames are $B:V_n\otimes\Oc^t\to V_m$ and $C:V_m\otimes\Oc^u\to V_r$, the inner face has frame $C(B\otimes I_u)$. Changes $h,k$ of the two frames give the change $h\otimes k$ of the composite. Ordered tensor bases identify the associators with the standard identifications. These formulas define the horizontal faces and degeneracies and commute with the vertical \v Cech operators. To justify realization, let $P\to E$ be the product of the frame torsors for one string of labels. Its multiplicity bundles admit frames on a Zariski open cover $U\to E$. Write $U_i$ for the terms of the cover's \v Cech nerve and $P_j$ for those of the torsor's \v Cech nerve. Form $U_i\times_E P_j$. For fixed $j$, realization in $i$ recovers the shape of $P_j$ by descent for the open cover pulled back to $P_j$. Indeed, mapping into any truncated test space gives precisely the descent diagram for the corresponding constant sheaf. See also \cite[Thm.~3.4 in the preprint]{Isaksen}. For fixed $i$, the torsor over $U_i$ has a section on each component coming from a tuple of opens, by restriction of a frame on its first open. Inserting that section gives an extra degeneracy, so realization in $j$ recovers the shape of $U_i$. Realizing in both orders and using open-cover descent once more identifies the realized torsor nerve with the shape of $E$. This argument only uses the auxiliary cover to verify the canonical augmentation. It applies to each degree of the frame resolution. In the resolution evaluation is the frame matrix itself. A change of frame gives its intertwining isomorphism. This also exhibits all the evaluation coherences before realization.\end{proof}

\begin{proposition}[What a finite frame remembers]\label{prop:order}
On $\Fr_{p,t}=U(pt)/(I_p\otimes U(t))$ with $t=l^n$, the reduced class $[W]-t$ of the universal multiplicity bundle has additive order exactly $p$. The telescope of these frame spaces along tensoring in the target by $I_l$ is weakly equivalent as a pointed space to $\fib(p:BU[1/l]\to BU[1/l])$, where $BU[1/l]$ denotes the additive rank-zero component of $\Omega^\infty R_0$.
\end{proposition}
\begin{proof}
Evaluation trivializes $W^{\oplus p}$, so $p([W]-t)=0$. Send a projective unitary $[u]\in PU(p)$ to the embedding $a\mapsto uau^{-1}\otimes I_t$. Pulling $W$ back gives $t$ copies of the multiplicity line on $PU(p)$. To compute its first Chern class, consider the circle bundle $U(p)\to PU(p)$. The restriction $H^1(U(p);\Z)\to H^1(U(1);\Z)$ is multiplication by $p$, by the determinant, and the transgression takes a generator to the Chern class. Exactness therefore gives order $p$. Thus $c_1(W)$ pulls back to $t$ times a class of order $p$. Since $(t,p)=1$, this detects order $p$ of the reduced $K$-class.

At each stage the quotient is the homotopy fiber of $BU(t)\to BU(pt)$ given by $p$ copies of a bundle. The vertical maps of the two towers take $l$ copies. Filtered homotopy colimits commute with finite homotopy limits of spaces, as one also sees by using Kan complexes and the finite simplicial interval to model the fiber. Identify the two telescopes with the rank-zero component of $\Omega^\infty R_0$ by the compatible maps $V\mapsto ([V]-t)/t$ and $V'\mapsto ([V']-pt)/t$. To see that these are weak equivalences, observe that in any fixed positive degree sufficiently large $t$ is in the stable range, and the direct limit of the stable Bott groups under multiplication by $l$ is $\Z[1/l]$ in even degrees and zero in odd degrees. The induced map between the telescopes is multiplication by $p$. Taking its homotopy fiber proves the telescope assertion.\end{proof}

\begin{proposition}[The loop space of the matrix nerve]\label{prop:rankcheck}
There is a pointed equivalence $\Omega|N\catC_{p,l}|\simeq\hocolim_N\Fr_{p,l^N}$. The normalized multiplicity bundles and their evaluation paths induce the equivalence \eqref{eq:input}.
\end{proposition}
\begin{proof}
Write $\mathcal D=\catC_{p,l}$, let $h_N(i)=\mathcal D(i,N)$, and use the standard embeddings from $N$ to $N+1$ to form the presheaf of spaces $T(i)=\hocolim_N h_N(i)$. The structure map induced by an arrow $f:i\to j$ is precomposition $T(j)\to T(i)$. We first check that it is an equivalence. The arrow $f$ is joined by a path to the standard embedding since its frame space is connected, so one can use the standard embedding for this check. For $N\ge j$ resolve the map of frame spaces by the map of fiber sequences for $BU(l^{N-j})\to BU(d_N)$ and $BU(l^{N-i})\to BU(d_N)$. On the first term the vertical map takes $l^{j-i}$ copies. On the second term it is the identity. This follows by restricting the target representation and identifying its multiplicity module with the old one tensored by $\C^{l^{j-i}}$. After taking telescopes the first vertical map is an equivalence by the stable range calculation in Proposition~\ref{prop:order}, since $l^{j-i}$ is a unit after localization. The second remains the identity. The maps on fibers are equivalences, proving the assertion for $T$.

The total homotopy colimit of $T$ over $\mathcal D^{\mathrm{op}}$ is contractible. Indeed, homotopy colimits commute, and the homotopy colimit of each representable $h_N$ is the nerve of the opposite overcategory $(\mathcal D\downarrow N)^{\mathrm{op}}$. The identity of $N$ is initial there and supplies its continuous contraction. The telescope of these contractible spaces is contractible. To identify the fiber of this total space over a vertex, view the topologically enriched category via singular mapping spaces. A diagram sending all arrows to equivalences factors through its groupoid completion $B\mathcal D^{\mathrm{op}}$. Restriction along the localization is fully faithful on diagrams in spaces carrying all arrows to equivalences, including maps of these diagrams to a constant diagram. By the mapping property of colimits, its colimit agrees with the colimit over $B\mathcal D^{\mathrm{op}}$. For a diagram on a space the latter is the total space of the family it classifies, with the original value as homotopy fiber at each vertex (the equivalence between families on $B$ and spaces over $B$). These identifications apply to the usual enriched bar model, or equivalently its singular nerve. Thus $T(0)$ is the homotopy fiber of a contractible space over $B\mathcal D^{\mathrm{op}}\cong B\mathcal D$. This proves the loop formula and, by Proposition~\ref{prop:order}, gives $\F_p$ in positive even degrees of $B\mathcal D$ and zero in odd degrees.

We construct the comparison before checking its homotopy groups. For $S=R_0$ (and later for $S=R$), take the grouplike multiplicative space $G_l(S)$ and its space of possible sections $V_{p,l}(S)$ given by
\[
 G_l(S)=\coprod_{a\in\Z}Y_{l^a}(S),\qquad
 V_{p,l}(S)=\coprod_{a\in\Z}Y_{pl^a}(S).
\]
Use right multiplication as the action. Inclusion of the rank-$p$ component gives an equivalence
\begin{equation}\label{eq:ranktransport}
 \PP_p(S)=Y_p(S)\hquot U(S)\ \xrightarrow{\simeq}\
                    V_{p,l}(S)\hquot G_l(S).
\end{equation}
Indeed every component is reached by multiplication by a power of the unit $l$, and an arrow whose source and target have rank $p$ has rank one. This is a fully faithful and essentially surjective inclusion of action groupoids. The ranks $pl^a$ are distinct in both coefficient rings. All inclusions in \eqref{eq:ranktransport} are natural for the coefficient maps used here.

We describe the map on the right of \eqref{eq:ranktransport} before normalizing the ranks. Work with standard coordinate spaces, their ordered tensor bases and the lexicographic Kronecker product. This makes the product strictly associative and unital. In degree $r$ consider the groupoid $\mathcal T_r$ of strings
\[
 V_0\otimes W_1\xrightarrow{e_1}V_1,\quad \ldots,\quad
 V_{r-1}\otimes W_r\xrightarrow{e_r}V_r
\]
with $\dim V_i=pl^{n_i}$, $\dim W_i=l^{n_i-n_{i-1}}$ and each $e_i$ an isomorphism. Isomorphisms are tuples of changes of coordinates at all the $V_i$ and $W_i$ commuting with the evaluations. Inner faces compose evaluations and tensor the corresponding multiplicities. Outer faces delete the end arrows. Degeneracies use the tensor unit.

Let $\mathcal A_r$ be the groupoid of tuples $(V_0,W_1,\ldots,W_r)$ in the action bar. Its first face replaces $V_0$ by $V_0\otimes W_1$. Its other faces and degeneracies use the tensor product and unit. There is a simplicial functor
\[
             s_\bullet:\mathcal A_\bullet\longrightarrow\mathcal T_\bullet
\]
forming the successive ordered tensor products with their tautological evaluations. In particular its first face agrees strictly with that of the bar. At a fixed degree the functor $u_r$ forgetting the later vertices and evaluations is an inverse up to natural isomorphism. In general it commutes with the first face only via $e_1$. We therefore invert $s_\bullet$ after realization. Indeed $u_rs_r$ is the identity and the vertex components of $s_ru_r\Rightarrow\id$ are the partial evaluations. In the frame coordinates of Proposition~\ref{prop:frames} these are
\[
 B_j(B_{j-1}\otimes I)\cdots(B_1\otimes I),\qquad 1\le j\le r,
\]
with identities of the indicated multiplicities. On the $W_i$ the components are identities. The intertwining equations make this isomorphism natural and continuous, and each parenthesization agrees on pure tensors. Thus $s_\bullet$ is a levelwise equivalence. A framed simplex maps to $\mathcal T_\bullet$ by its actual evaluation matrices. Two choices $B$ and $B(I\otimes h)$ are related by the corresponding frame change, with inverse $h^{-1}$ on the multiplicity coordinates in the direction from the first evaluation to the second. The composite changes use tensor products by \eqref{eq:evaluation}. This supplies the map in both simplicial directions. Passing through the inverse of the realized $s_\bullet$ and applying the multiplicative vector-bundle model of $K$-theory gives the map to the right of \eqref{eq:ranktransport}. The formulas work for compact frames and, by the compact comparison, for complex general linear frames.

Transport back along \eqref{eq:ranktransport} gives \eqref{eq:input}. In coordinates transport at vertex $n$ is multiplication by $l^{-n}$. Hence the section is $l^{-n}[V_n]$ and the arrow $n\to m$ acts by $l^{-(m-n)}[W_f]$, with the path induced by $e_f$. This describes division by $l$ using the inverse of a single equivalence of groupoids. Its inverse, together with inverse-equivalence data, has contractible space of choices. In particular the definition makes simultaneous choices for strings of all lengths. Projection of the rank-$p$ action groupoid records the normalized multiplicity unit.

Fix $j\ge1$ and choose $n$ so that $d_n\ge j$. The stable range $2j-1<2d_n$ for $U(d_n)\to U$ gives a rank-$d_n$ bundle $V$ on $S^{2j}$ with $[V]=d_n+b$, where $b$ is a reduced Bott generator. Its projective frame bundle defines a sphere in $BPU(d_n)\to B\mathcal D$. To compute the map just constructed on this sphere, choose unitary transition functions $g_{ij}$ for $V$. The transition for $\End(V)$ is $\operatorname{Ad}(g_{ij})$. Its multiplicity line consists of intertwiners and has the distinguished frame $g_{ij}$, since $g_{ij}a=\operatorname{Ad}(g_{ij})(a)g_{ij}$. Composition carries the chosen frames to their products, so the cocycle for $V$ trivializes the multiplicity units coherently. In those frames the evaluation is exactly $g_{ij}$ and the sections glue to $l^{-n}[V]$. Thus this sphere maps into the rank fiber with section $p+l^{-n}b$. By the orbit sequence in Lemma~\ref{lem:orbit} its image in $\pi_{2j}\PP_p(R_0)$ is $l^{-n}$ modulo $p$, a generator. Source and target are connected, have groups of order $p$ in those degrees and have zero odd groups. The map is a weak equivalence. This proof also explains why the scalar section, with its evaluation paths, is the correct comparison for use over another field.
\end{proof}

\section{Geometric realization and Frobenius}\label{sec:comparison}
Let $k=\F_q$, $\bar k=\overline{\F}_q$, and $\Pi_p(T)$ denote the pro-$p$ completion of the \'etale shape of $T$. We test on truncated connected spaces with finite $p$-group homotopy groups and allow finite disjoint unions of such spaces. We use the completion characterized by maps to such test spaces. For a simplicial scheme we take the derived realization of the levelwise shapes in pro-$p$ spaces. Equivalently maps into each test space are the totalization of the levelwise mapping spaces. An infinite set of object labels always denotes an indexed coproduct before this realization. For a pro-space $P=\{P_i\}_{i\in I}$ we write $\holim P=\holim_{i\in I}P_i$ for its materialization in ordinary spaces. For nilpotent spaces of finite mod-$p$ type, materialization of pro-$p$ completion gives ordinary Bousfield--Kan $p$-completion \cite[Prop.~2.11]{BH}. These conventions avoid interchanging materialization with arbitrary colimits.

\begin{lemma}[Specialization for the resolution]\label{lem:specialization}
Let $W=W(\bar k)$ and choose an embedding $W\hookrightarrow\C$. For every finite product $P$ of general linear groups defined over $\Z$, the natural maps
\[
 \Pi_p(P_{\bar k})\longrightarrow\Pi_p(P_W)
                 \longleftarrow\Pi_p(P_{\C})
\]
are equivalences. The comparison is natural for morphisms of these schemes over $\Z$, including maps that are not group homomorphisms. On the complex end the analytic comparison identifies this diagram with the completed diagram of spaces of complex matrices.
\end{lemma}
\begin{proof}
The Witt ring is a strictly henselian discrete valuation ring. Its fraction field embeds in $\C$ as an abstract field by choosing a transcendence basis and extending to an algebraic closure. In degree zero and for higher cohomology the two base changes give isomorphisms for the constant sheaf $\F_p$ on $\base W$ because every \'etale cover of the strictly local base has a section, and both residue and comparison fields are algebraically closed. All the twists $\F_p(i)$ are also constant here since $p$ is invertible and its roots of unity lift.

Let $T_j$ be the scheme of $j$ independent columns in $\Oc^d$, with $T_0=\base W$. Over $T_j$, $T_{j+1}$ is the complement of the rank-$j$ span subbundle inside the trivial rank-$d$ bundle. Let $c=d-j$. Relative purity for this smooth pair and homotopy invariance for vector bundles give the localization sequence with terms
\[
 H^{i-2c}(T_j,\F_p(-c))\longrightarrow H^i(T_j,\F_p)
 \longrightarrow H^i(T_{j+1},\F_p)
 \longrightarrow H^{i-2c+1}(T_j,\F_p(-c)).
\]
Compatibility of relative purity with both base changes is \cite[Exp.~XVI, Cor.~3.8.1]{SGA}. Induction using the exact sequences gives both isomorphisms on cohomology through $T_d=\GL_d$. The same construction can start over a product already treated, adding the columns of the next factor. This proves the assertion on cohomology for every required product. All the schemes under consideration are connected.

For completeness, mod-$p$ cohomology equivalences between connected shapes induce equivalences on their pro-$p$ completions. One can test successively against $K(\F_p,i)$ and against their iterated principal fibrations. A finite $p$-group admits a central filtration with order-$p$ quotients. A finite $p$-group module with $p$-group monodromy likewise has an invariant filtration with trivial order-$p$ quotients. Refining the Postnikov tower by these filtrations builds every connected $p$-finite test space by principal stages. Mapping into these stages gives the claim by homotopy pullback and induction. Finally Artin's complex comparison identifies the pro-$p$ shape of each complex scheme with the completion of its analytic homotopy type \cite{AM}. All comparison arrows are induced by base change or analytification. Thus the equivalences respect each specified morphism, although the column filtration used to prove they are equivalences need not be preserved by that morphism.\end{proof}

\begin{corollary}\label{cor:underlying}
There is an equivalence of pro-$p$ spaces between $\Pi_p(N\catE_{p,l,\bar k})$ and the pro-$p$ completion of $|N\catC_{p,l}|$. Its materialization is equivalent to $Z$.
\end{corollary}
\begin{proof}
Apply Lemma~\ref{lem:specialization} to every piece of Proposition~\ref{prop:frames}. Take the coproduct over labels and the two homotopy realizations, all in pro-$p$ spaces. Levelwise equivalences induce equivalences of these homotopy colimits. On the complex end the inclusion of compact frames, or of compact groups in the frame resolutions, is a levelwise equivalence. Topological pro-$p$ completion is a left adjoint, so this end is the completion of the realized compact nerve. Lemma~\ref{lem:orbit} and the nilpotent finite-type comparison finish the proof. Finite mod-$p$ type here also follows directly from the simply connected Postnikov tower with finite homotopy groups in each degree.\end{proof}

An underlying equivalence does not by itself identify the arithmetic operation. We construct a map into the space of pairs in a model on which Frobenius acts on all the defining matrices. The following details specify how finite-dimensional matrix operations enter ordinary spectrum-valued $K$-theory.

\begin{lemma}[The coefficient ring and its operator]\label{lem:ring}
Applying geometric pro-$p$ realization to the groupoid of finite-dimensional vector spaces and their isomorphisms over $\bar k$, taking additive group completion on its rank-labeled components, $p$-completing the connective spectrum, and inverting Bott yields a ring spectrum equivalent to $R$. Under the comparison of Lemma~\ref{lem:specialization}, the entrywise $q$-power operation is the multiplicative Adams operation $\psi^q$ on $R$.
\end{lemma}
\begin{proof}
Here is a precise order for the constructions. On a connected product $P$ as in Lemma~\ref{lem:specialization}, use the space $J_B(P)=\holim\,\Pi_p(P_B)$ for $B=\bar k,W,\C$. The canonical product comparisons for $J_B$ are equivalences. Indeed, at the complex end they are the product comparisons for completion of products of connected nilpotent finite-type spaces. The two natural base-change arrows then give the same property at the other ends. This yields product-preserving functors up to coherent equivalence, since the comparisons are induced by the projections. Moreover the pro-$p$ completion of $J_B(P)$ recovers $\Pi_p(P_B)$. Indeed at the complex end $P(\C)\to P(\C)^\wedge_p$ is a mod-$p$ equivalence. Consequently one may use the ordinary spaces $J_B(P)$ in the matrix diagrams, keep the rank labels discrete, and complete their derived realization. Testing against $p$-finite spaces shows this gives the pro-$p$ realization used in Corollary~\ref{cor:underlying}.

Take objects indexed by $d\ge0$ and automorphism spaces $J_B(\GL_d)$, with $\GL_0=1$. Their bar construction has components $BJ_B(\GL_d)$. Direct sum, tensor product, and all the symmetries and distributivity isomorphisms are given by block matrices, Kronecker products and fixed permutation matrices. Applying $J_B$ to these diagrams gives a commutative semiring space, compatibly along the two base changes. Equivalently use the nerve of the matrix groupoid with its two symmetric monoidal structures and take its functorial multiplicative group completion for direct sum \cite[\S\S6--7]{May}. On the complex end there is a map from the usual groupoid of complex vector spaces, preserving both operations. On each component this is $BU(d)\to B(U(d)^\wedge_p)\simeq BU(d)^\wedge_p$. The last equivalence follows by looping $BU(d)\to BU(d)^\wedge_p$ in the simply connected fibration model. In particular the map is a mod-$p$ equivalence componentwise.

To see explicitly why the resulting connective spectra agree after completion, stabilize by adding a trivial line. The group-completion theorem identifies the homology of the identity component with the homology of this telescope. Every stage is simply connected, and the group-completed component is a connected infinite loop space, hence simple. The telescope comparison to the group-completed component is an integral homology equivalence and an equivalence on fundamental groups (both vanish, using simplicity and $H_1=0$). It is consequently a weak equivalence. In each positive degree one can therefore compute homotopy groups at a stage in the usual unitary stable range. The map to the completed-stage telescope is $\Z\to\Z_p$ in positive even degrees and an isomorphism of zero groups in odd degrees. It is the identity on the rank group $\Z$. Passing to cofibers of $p^v$ and taking the limit identifies the derived $p$-completed connective spectra. The uncompleted complex groupoid gives $\ku$ by the vector-bundle model for connective complex $K$-theory. We have thus obtained $\ku^\wedge_p$ with both operations. Bott inversion gives $R$.

On the special fiber the entrywise $q$-power map commutes with all these operations and fixes the symmetry matrices. On lines it is the homomorphism $z\mapsto z^q$ of $\Gm$. Hence it commutes with the inclusion of lines as a map of multiplicative group spaces and induces the $q$-th tensor-power operation there. This identifies its action on Bott as $\beta\mapsto q\beta$, so it extends across Bott inversion. To identify the ring map including its coherence, use Snaith's presentation
\[
          \Sigma^\infty_+BU(1)[\beta^{-1}]\simeq\KU
\]
by the universal line, as a commutative ring spectrum. The restriction along the universal line of our map is the tensor-power map as a multiplicative map. The adjunction for $\Sigma^\infty_+$ and the universal property of Bott inversion identify its composite $\KU\to R$ with the Adams operation. The same holds on $R$. In fact $\KU\to R$ is a mod-$p$ equivalence of spectra and $R$ is derived $p$-complete. Localization at the mod-$p$ Moore spectrum is compatible with tensor products, since smashing a mod-$p$ equivalence with any spectrum preserves that equivalence. Its universal property therefore also applies to commutative ring maps into $R$. More explicitly, write $q=s^a$ for the characteristic prime $s$. The $s$-power map on the universal line gives the stable operation $\KU\to\KU[1/s]$ by Snaith's presentation \cite{Snaith}, as explained in \cite[Prop.~IV.1.12(ii), footnote~30]{NS}. Since $s\ne p$, it extends to the $p$-complete coefficient ring and its $a$-th iterate is $\psi^q$. The power map on $\Gm$ is defined over $\Z$, so the line comparison above is a comparison of multiplicative maps through the entire base-change diagram. This specifies a homotopy of the induced ring maps by the universal properties just used.\end{proof}

\begin{theorem}[Comparison with the rank section]\label{thm:compar}
There is an equivalence in $\operatorname{Fun}(B\Z,\mathcal S_*)$, the category of pointed spaces with homotopy-coherent cyclic action, for which the positive generator acts as displayed
\[
 \big(\holim\,\Pi_p(N\catE_{p,l,\bar k}),F_q\big)
       \simeq \big(\PP_p(R),\psi^q\big).
\]
Under it the multiplicity-line classifying map agrees with the projection to $BU(R)$, equivariantly for the specified operator. Here $BU(R)$ denotes $B(\GL_1(R)_1)$.
\end{theorem}
\begin{proof}
Use the simultaneous frame resolution. At vertex $n$ the normalized scalar section is $x_n=l^{-n}[V_n]$. An arrow $f:n\to m$ gives a rank-one unit $u_f=l^{-(m-n)}[W_f]$ and the evaluation path
\begin{equation}\label{eq:path}
                         u_fx_n\simeq x_m .
\end{equation}
In this formula brackets denote points (in a family, maps of spaces) in the group-completed vector-bundle model. An isomorphism of vector bundles supplies a path. Apply \eqref{eq:ranktransport} in the coefficient model of Lemma~\ref{lem:ring}. The underlying unnormalized construction uses only evaluations, tensor products and isomorphisms of multiplicity spaces. Frobenius preserves each rank and fixes the standard objects. Naturality of the inclusion in \eqref{eq:ranktransport} therefore transports the normalized diagram and its projection equivariantly. The path \eqref{eq:path} is essential even when both endpoints have the same numerical rank.

More explicitly, on a chart with a frame for $W_f$, the bundle is the standard multiplicity module and the evaluation is the displayed matrix $B$ in $\GL_{d_m}$. On the double chart $B$ and $B(I\otimes h)$ are identified by the change $h$ of multiplicity module. On a chain, composition uses $C(B\otimes I)$, with changes $h\otimes k$. Thus the evaluations give a natural diagram of pairs in the action groupoid. Each arrow consists of the unit and a path from its action on the source to the target. The associativity diagrams for composing these paths are the nerves of the commutative diagrams of actual isomorphisms in Lemma~\ref{lem:mult}. Equivalently use the two-sided bar of the action, in which an edge with its final endpoint identified is precisely this datum. Passing from matrix isomorphisms to paths by the groupoid nerve and then group completion preserves all such diagrams. The construction is defined in each of the three $J_B$ models of Lemma~\ref{lem:ring}. Omitting the evaluations and vertices' sections gives the map that retains the multiplicity units and their tensor identifications.

On the complex end this map of pairs is exactly \eqref{eq:input} after coefficient extension. To check it, use right projective modules. In the Morita coordinate $P\mapsto P\otimes_{\End(V_n)}V_n$, extension of scalars along $f$ becomes
\[
 P\otimes_{\End(V_n)}V_m\cong
 (P\otimes_{\End(V_n)}V_n)\otimes W_f.
\]
The free algebra module corresponds to $V_n$. This identifies both the line map and its scalar-section path with the ones just constructed, naturally on chains. Lemma~\ref{lem:orbit} shows it is an equivalence after completion. By Corollary~\ref{cor:underlying} and the simultaneous comparison of the coefficient diagrams, the special-fiber map is also an equivalence. The map from its ordinary resolved model to $Z$ extends through completion since $Z$ is $p$-complete. The same applies to the projection target $BU(R)$, a simply connected $p$-complete space with finitely generated $\Z_p$-homotopy groups in each degree.

The entrywise $q$-power map commutes with block and tensor products and with every evaluation and its frame changes. Functoriality therefore supplies a specified based homotopy between applying the comparison after Frobenius and applying the coefficient operator after the comparison. It also supplies this homotopy for the projection forgetting the section, as a map of arrows. Composing with the homotopy of coefficient ring maps from Lemma~\ref{lem:ring} identifies the target operator with $\psi^q$. It is an equivalence since $q$ is a $p$-adic unit, as is seen on Bott powers and on ranks. The established underlying equivalence then implies that the relative $q$-power endomorphism $F_q$ on the geometric fiber induces a self-equivalence on this realization.

To spell out the cyclic coherence, let $u$ and $v$ be based self-equivalences of spaces $X$ and $Y$. A map between their local systems over $B\Z\simeq S^1$ consists of a based map $f:X\to Y$ and a based path $fu\simeq vf$. Indeed trivialize the two systems over the interval and glue its endpoints using $u$ and $v$. The section space of the resulting mapping-space system is the homotopy equalizer of $(-)\circ u$ and $v\circ(-)$ on $\Map_*(X,Y)$. This describes the full mapping space of cyclic diagrams. The same argument in the category of pointed arrows applies to the projection. The preceding homotopy thus gives the required morphism of cyclic diagrams, and equivalences of diagrams are detected on the fiber. Continuous action of $\widehat\Z$ on the finite stages is addressed separately in Lemma~\ref{lem:cyclic}.
\end{proof}

We use the covariant action of arithmetic Frobenius $\sigma:\lambda\mapsto\lambda^q$, characterized by $\zeta\mapsto\zeta^q$ on roots of unity of order prime to the characteristic. For a $k$-scheme $Y$ the left action on its geometric shape uses the scheme map induced by $\sigma^{-1}$ on scalars. Indeed the scalar-base map induced by $\sigma$ composed with the relative $q$-power endomorphism of $\bar Y$ is absolute $q$-Frobenius. The latter induces the identity on the \'etale site up to the canonical natural isomorphism supplied by relative Frobenius on \'etale objects \cite[Tag 03SL]{Stacks}. The relative $q$-power map therefore models the stated covariant action, naturally in $Y$. The inverse Galois generator would give $(\psi^q)^{-1}$. In our convention the coefficient of $\pi_{2j}Z$ is $\F_p(j)=\mu_p^{\otimes j}$, with the first Chern class normalization in weight one.

\section{Arithmetic LABs and effective descent}\label{sec:descent}
Let $G_k=\operatorname{Gal}(\bar k/k)\cong\widehat{\Z}$, with the generator convention of Section~\ref{sec:comparison}. Put $Z_n=\tau_{\le n}Z$. These pointed spaces are $\pi$-finite, meaning that they have finite homotopy groups and only finitely many nonzero ones. The distinction between a $\pi$-finite stage and its whole infinite tower matters when specifying continuity. For example the degree-one Tate character modulo $p$ can have order $p-1$, even though the geometric homotopy groups are $p$-groups. We keep the full profinite Galois group.

\begin{lemma}[Extending cyclic monodromy]\label{lem:cyclic}
Let $T$ be a $\pi$-finite space with a self-equivalence $u$. The cyclic local system with monodromy $u$ determines a continuous local system with fiber $T$ on $B\widehat\Z$, with a contractible space of choices of extension with specified identification on $B\Z$. Its space of continuous sections is equivalent to the homotopy equalizer of $1,u:T\rightrightarrows T$. The assertions hold functorially for diagrams of $\pi$-finite spaces indexed by finite posets, in particular for compatible Postnikov truncations.
\end{lemma}
\begin{proof}
The profinite homotopy completion of $S^1=B\Z$ is $B\widehat\Z$ \cite[Ex.~3.2]{QuickCircle}. This can also be checked on fundamental groups and finite local coefficients. Continuous and ordinary cyclic cohomology have invariants in degree zero, coinvariants in degree one and vanish in larger degrees. For the continuous calculation a crossed homomorphism with any prescribed value $a$ on the generator factors through a finite quotient. The product of the order of the action and the exponent of the module gives a period for which the norm of $a$ vanishes. Higher vanishing is cohomological dimension one for the absolute Galois group of a finite field.

The space $B\Aut(T)$ is $\pi$-finite. Indeed maps of two $\pi$-finite spaces form a $\pi$-finite space. To see this, take a simplicial model of the source finite in each degree (constructed inductively by finite-group Postnikov stages), and a degreewise finite, truncated coskeletal Kan model for the target. A simplex of the mapping space is then determined by finitely many finite choices, and the mapping space is truncated. The union of equivalence components of $\Map(T,T)$ has the same finiteness property. Delooping adds one degree and retains finiteness. The universal $T$-bundle $T\hquot\Aut(T)$ also has $\pi$-finite total space by the homotopy exact sequence. Maps from the circle into either the base or the total space therefore extend along completion, with equivalence on mapping spaces. Take the homotopy fiber of the map of these mapping spaces at the classifying map for $u$. On the profinite side this is the section space of the continuous system. On the circle side a section is a point of $T$ with a path to its image under $u$.

For a finite chain of truncation maps use its diagram of spaces as the fiber datum. Its automorphism space is the union of the invertible components in a finite homotopy limit of mapping spaces (one for each nondegenerate chain in the finite indexing poset). It too is $\pi$-finite. The same extension argument is natural on restriction to shorter chains. Taking the inverse limit of these compatible extensions gives a local system at every stage of the tower with the successive transition maps. The pointed version follows by including the map from a point as part of the diagram.\end{proof}

\begin{definition}\label{def:arithmetic}
Let $\mathcal Z_n$ be the finite locally constant sheaf of pointed spaces on $(\base k)_{\et}$ associated with $Z_n$ and the monodromy $\psi^q$. For a $k$-scheme $a:X\to\base k$, define the space of \emph{completed coherent arithmetic LABs of type $(p,l)$} by
\begin{equation}\label{eq:def}
                 \LAB(X)=\holim_n\Gamma(X_{\et},a^*\mathcal Z_n).
\end{equation}
Sections and the inverse limit are derived. Classes mean components of this space. A chosen global section through stage $n$ is part of an object together with all the identifications under truncation.
\end{definition}

The monodromy equivalence identifies finite locally constant sheaves of spaces with representations of the profinite \'etale shape in $\pi$-finite spaces \cite[Thm.~4.3]{Hoyois}. Over the field this shape is $BG_k$. Lemma~\ref{lem:cyclic} therefore constructs the coefficients in Definition~\ref{def:arithmetic}. Theorem~\ref{thm:compar} gives the same coefficients by truncating the geometric matrix nerve with its Frobenius. The definition requires only finite-stage local constancy. At the geometric point the space of objects is $Z$ since spaces are Postnikov complete. The word \emph{completed} refers to the realized groupoid of matrix data, its geometric $p$-completion, and the subsequent compatible Postnikov stages. These choices specify the arithmetic theory whose descent is asserted below.

\paragraph{What descent asserts.}
The hypercover assertion follows formally from the definition by sections of truncated local systems. The geometric input is the identification of those systems, with their transition maps and Frobenius, from the matrix category in Theorem~\ref{thm:compar}. Formula~\eqref{eq:variety} then uses Galois descent for the shape of $X$. The field computation for the coefficient model uses Lemma~\ref{lem:orbit} and cyclic descent. Identifying the determinant of an actual algebra on a curve uses the evaluation map of Theorem~\ref{thm:evaluation} and its compatibility with Proposition~\ref{prop:first-stage}. Section~\ref{sec:scope} treats strict diagrams with ordinary descent isomorphisms.

\begin{theorem}[Hyperdescent of coherent sections and the Galois formula]\label{thm:descent}
For any \'etale hypercover $V_\bullet\to X$, restriction gives a natural equivalence
\[
       \LAB(X)\xrightarrow{\simeq}\Tot\bigl(\LAB(V_\bullet)\bigr).
\]
If $X$ is a geometrically connected variety over $k$, there is also a natural equivalence
\begin{equation}\label{eq:variety}
 \LAB(X)\simeq \holim_n\Map_{\cts}(\het(\bar X), Z_n)^{h_{\cts}G_k},
 \qquad \bar X=X\times_k\bar k .
\end{equation}
Here continuous mapping spaces and homotopy fixed points are derived at each finite stage. The action on the geometric source is retained when taking equivariant maps. Frobenius acts on maps by $f\mapsto\psi^q\circ f\circ F_{\bar X}^{-1}$.
\end{theorem}
\begin{proof}
A truncated sheaf of spaces is hypercomplete. Indeed the realization of a hypercover in the sheaf topos maps to the covered object by an infinitely connective morphism. Mapping that morphism into a truncated object gives an equivalence. Written in terms of sections this is exactly totalization \cite{DHI}. The pullback $a^*\mathcal Z_n$ is still $n$-truncated and satisfies this property. Write down the section equivalence at every $n$ and interchange the two homotopy limits (over $n$ and over the simplex category). This gives the first assertion. In particular, the homotopy fiber of restriction over a specified coherent descent datum is contractible. For a finite Galois cover this identifies the result with homotopy fixed points of sections over the cover under its deck group, via its \v Cech nerve.

For the second assertion use the profinite \'etale shape, retaining its map to $BG_k$. Quick's Galois descent theorem \cite[Thm.~3.5]{Quick} gives an equivalence over $BG_k$ between $\het(X)$ and the continuous homotopy quotient of the geometric shape under $G_k$. Here $\het(\bar X)$ with its action means the continuous Galois model, equivalently the profinite model formed using the finite Galois subextensions. For a finite locally constant coefficient with fiber $Z_n$, sections are maps over $BG_k$ from $\het(X)$ to $Z_n\hquot_{\cts}G_k$. This follows from the monodromy equivalence, or by applying the classifying property to the universal bundle and taking the fiber over its classifying map. Pulling back to $EG_k$ identifies such maps with derived continuous equivariant maps from $\het(\bar X)$ to $Z_n$. Acting on an ordinary map conjugates the source and target actions, giving the displayed formula for the generator. Take the limit over $n$. The profinite model accounts for the entire tower of finite Galois extensions underlying $\bar X\to X$.\end{proof}

\begin{proposition}[Forgetting the section in the continuous theory]\label{prop:continuous-units}
Let $B=BU(R)=B(\GL_1(R)_1)$ and let $P:Z\to B$ forget the rank-$p$ section. There is a continuous theory $\UnitTw$ of twists with structure group in the rank-one component and a natural map
\[
                      P_X:\LAB(X)\longrightarrow\UnitTw(X)
\]
on $k$-schemes. Both sides satisfy \'etale hyperdescent. On $F=\F_{q^r}$ this arrow is naturally identified with
\[
                Z^{h\psi^{q^r}}\longrightarrow B^{h\psi^{q^r}},
\]
where the superscript denotes the homotopy equalizer of the identity and the indicated Adams operation.
\end{proposition}
\begin{proof}
The spectrum $\mathrm{gl}_1(R)$ is the connective spectrum of multiplicative units, with zeroth space $\GL_1(R)$. Set
\[
 E_U=\Sigma\tau_{\ge1}\mathrm{gl}_1(R),\qquad
 B_{n,v}=\Omega^\infty\tau_{\le n}(E_U/p^v)
 \quad (n\ge0,\ v\ge1).
\]
Here $E_U/p^v$ is the cofiber of multiplication by $p^v$ on the spectrum $E_U$. Thus $\Omega^\infty E_U\simeq B$ is the multiplicative delooping. In positive degrees $\GL_1(R)$ has the homotopy groups of $\Omega^\infty R$, since it is a union of components. Additive translation from the component of $1$ to that of $0$ commutes with $\psi^q$. Consequently $\pi_{2j+1}E_U=\Z_p$ with action $q^j$ for $j\ge1$, and all other groups vanish. In particular $\pi_3 B=\Z_p$, so truncation of $B$ alone does not give finite coefficients from degree three onward.

The cofiber sequence and torsion freeness show that $B_{n,v}$ has $\Z/p^v$ in degrees $2j+1\le n$ for $j\ge1$, and no other positive homotopy groups. It is connected and $\pi$-finite. The quotient transition maps induce ordinary reduction on these groups. Postnikov convergence first recovers $\Omega^\infty(E_U/p^v)$ at fixed $v$. The inverse limit over $v$ then recovers $B$ because reduction is surjective degree by degree, the Milnor $\lim^1$ terms vanish, and $\Z_p=\lim_v\Z/p^v$.

Write $Z_n=\tau_{\le n}Z$. The composite $Z\to B\to B_{n,v}$ induces $Z_n\to B_{n,v}$ by the universal property of truncation. These maps are natural in $(n,v)$ and equivariant for $\psi^q$, since $P$ and each operation on the coefficient spectra are functorial. For any finite rectangle of indices, apply Lemma~\ref{lem:cyclic} to the corresponding pointed diagram of arrows $Z_n\to B_{n,v}$. Restriction to a smaller rectangle respects the extension, with a contractible space of choices relative to the cyclic diagram. Passing to the limit over rectangles thus supplies compatible continuous local systems $\mathcal B_{n,v}$ on $(\base k)_{\et}$ and maps $\mathcal Z_n\to\mathcal B_{n,v}$.

For $a:X\to\base k$ define
\[
        \UnitTw(X)=\holim_{n,v}\Gamma(X_{\et},a^*\mathcal B_{n,v}).
\]
Taking sections of the stage maps and passing to this limit defines $P_X$, naturally in $X$. The argument for hyperdescent in Theorem~\ref{thm:descent} applies at each truncated stage and hence to the limit. Over $\F_{q^r}$ Lemma~\ref{lem:cyclic} computes these same sections by the cyclic operator $\psi^{q^r}$. Homotopy equalizers commute with inverse limits. Using $Z\simeq\holim_n Z_n$ and $B\simeq\holim_{n,v}B_{n,v}$ gives the stated arrow.
\end{proof}

\subsection*{Evaluating algebraic matrix data}

To associate a coherent arithmetic section to an algebra, we first evaluate families of split embeddings. The construction must descend simultaneously along the operators of the nerve and along the Postnikov maps. The following finite-stage observation permits us to perform this descent using a single Frobenius.

\begin{lemma}[Restriction to the dense cyclic subgroup]\label{lem:cyclic-source}
Let $a:Y\to\base k$ be separated of finite type and $\bar Y=Y\times_k\bar k$. For every $n$ the natural restriction is an equivalence
\begin{equation}\label{eq:cyclic-source}
 \Res_{Y,n}:\Gamma(Y_{\et},a^*\mathcal Z_n)
 \ \xrightarrow{\simeq}\
 \Map_{\cts}\bigl(\het(\bar Y),Z_n\bigr)^{h\Z}.
\end{equation}
On the right the generator acts on maps by the formula in Theorem~\ref{thm:descent}. The homotopy fixed points are for the discrete infinite cyclic group. The equivalence is natural in $Y$ and in truncation.
\end{lemma}
\begin{proof}
Pull back a section to $\bar Y$ and retain the descent isomorphism for the chosen generator. By the defining property of the geometric shape this is the indicated map. We first prove the analogous assertion for $K(A,d)$, where $A$ is a finite abelian $p$-group with continuous $G_k$-action, viewed also as a sheaf on $k$.

Let $C$ be the geometric stalk of $Ra_*a^*A$, regarded as a bounded-below complex of discrete $G_k$-modules. Its underlying complex is $R\Gamma(\bar Y_{\et},A)$ with the indicated coefficient action. Indeed the stalk is computed over the finite extensions of $k$ and cohomology commutes with the resulting limit of schemes. Here $Y$ is quasi-compact and quasi-separated. This is the cochain model for the Hochschild--Serre calculation \cite[\S14, Thm.~14.9 and Remark~14.10]{Milne}. In this model the map to be checked is restriction
\[
 R\Gamma(Y_{\et},a^*A)\simeq R\Gamma_{\cts}(G_k,C)
      \longrightarrow R\Gamma(\Z,C)
      \simeq\fib\bigl(\sigma-1:C\longrightarrow C\bigr),
\]
where $\sigma$ is arithmetic Frobenius. The last equivalence uses the length-one free resolution of the trivial $\Z[\Z]$-module.

For $M_b=H^b(C)$ the induced maps on the second pages of the two hypercohomology spectral sequences are
\[
         H^i_{\cts}(G_k,M_b)\longrightarrow H^i(\Z,M_b).
\]
Both sides vanish for $i>1$ and restriction identifies the invariants in degree zero by density. In degree one a crossed homomorphism on $\Z$ is determined by its value $x$ on the generator. The orbit of $x$ is finite by continuity of the action on the discrete module. Its translates generate a finite subgroup since they are torsion. If the action there has period $e$ and the subgroup has exponent $h$, then $\sum_{i=0}^{eh-1}\sigma^i x=0$. Hence this crossed homomorphism factors through $\Z/(eh)$ and extends continuously to $G_k$. Density gives uniqueness, and coboundaries correspond to $(\sigma-1)M_b$ on both sides. Thus the restriction is an isomorphism in degree one as well.

The spectral sequences converge, with only two columns from the second page on. Thus the displayed cochain map is a quasi-isomorphism. Shifting by the degree of the Eilenberg--Mac Lane coefficient and passing to the associated space proves the assertion for $K(A,d)$, including components.

The geometric fibers of our tower are pointed and simply connected. At a nonzero stage $m$ the homotopy sheaf on the preceding stage is pulled back from the $G_k$-module $A_m=\pi_m Z$. Indeed its geometric monodromy is trivial, and its descent action is the one at the basepoint. With this fixed band the Postnikov extension is a torsor for $K(A_m,m)$, classified by a map to $K(A_m,m+1)$. Thus the new stage is the homotopy pullback of that map along the zero section. One can see the torsor description by observing that the self-equivalences of $K(A_m,m)$ inducing the identity on $A_m$ are precisely the translations up to coherent equivalence. Evaluation at zero is an equivalence on that subspace, since the based identity component is contractible. Indeed its positive homotopy groups are reduced cohomology groups of $K(A_m,m)$ below degree $m$, hence zero. Both constructions in \eqref{eq:cyclic-source} preserve these homotopy pullbacks. Induction from the point, using the comparison just proved for the classifying spaces of the layers, proves the lemma. The comparisons are restrictions throughout, which gives the asserted naturality.
\end{proof}

Work on the big \'etale site of $k$-schemes. We regard $\LAB$ as a sheaf of spaces by Theorem~\ref{thm:descent}. Let $\BarN_\bullet=N\catE_{p,l,k}$ with each term regarded as a coproduct of representable sheaves indexed by the strings of labels. Denote its realization in \'etale sheaves by $|\BarN_\bullet|_{\et}$. Write $\Az_d(X)$ for the groupoid of Azumaya algebras of degree $d$ over $X$ and their algebra isomorphisms. The groupoid is understood via its nerve when used as a space.

\begin{theorem}[Evaluation of the algebraic nerve]\label{thm:evaluation}
Put $P=\Pi_p(N\catE_{p,l,\bar k})$ and let $MP=\holim P$ be its materialization. Give $MP$ and $Z$ the cyclic actions of Theorem~\ref{thm:compar}. There is a natural equivalence of mapping spaces
\begin{equation}\label{eq:evaluation-space}
 \Map_{\Sh_{\et}(k)}\bigl(|\BarN_\bullet|_{\et},\LAB\bigr)
       \simeq \Map_{\operatorname{Fun}(B\Z,\mathcal S)}(MP,Z),
\end{equation}
where $\mathcal S$ denotes spaces. The pointed version holds at the standard size-$p$ vertex. Fixing the comparison of Theorem~\ref{thm:compar} specifies a natural map of \'etale sheaves of spaces
\begin{equation}\label{eq:eval-sheaf}
             \evmat:|\BarN_\bullet|_{\et}\longrightarrow\LAB .
\end{equation}
At every finite stage it evaluates a geometric string by the comparison of Theorem~\ref{thm:compar}. In particular, for a $k$-scheme $X$ and every $n\ge0$ there are natural maps
\[
 \left|N\bigl(\catE_{p,l,k}(X)\bigr)\right|\longrightarrow\LAB(X),
 \qquad
 \rho_{n,X}:\Az_{pl^n}(X)\longrightarrow\LAB(X).
\]
Here the first source uses the discrete sets of global embeddings between the specified split algebras. The second map sends the standard algebra to the corresponding vertex and agrees on its automorphisms with the first map. A unital embedding of Azumaya algebras of allowed degrees gives a path between their images, compatibly with composition.
\end{theorem}
\begin{proof}
\emph{The geometric pro-space.}
Write $L=|N\catC_{p,l}|$ and $D_p$ for the pro-$p$ completion functor, left adjoint to materialization $M$. Corollary~\ref{cor:underlying} gives $P\simeq D_p L$ on forgetting the action. By Proposition~\ref{prop:rankcheck} and Lemma~\ref{lem:orbit}, $L$ is simply connected with finite $p$-groups in every positive degree. Consequently each $\tau_{\le m}L$ is a $p$-finite test space. For any $d$-truncated $p$-finite space $T$ we have
\[
 \Map_{\mathrm{Pro}}(\{\tau_{\le m}L\}_m,T)
 \simeq\operatorname*{colim}_m\Map(\tau_{\le m}L,T)
 \simeq\Map(L,T).
\]
The last comparison is already an equivalence at each $m\ge d$. The tower therefore represents $D_p L$ and its materialization recovers $L$ by Postnikov convergence. In particular the unit $\eta_L:L\to MD_p L$ is an equivalence. The triangle identity
$\varepsilon_{D_p L}\circ D_p(\eta_L)\simeq\id_{D_p L}$ implies that the counit
\[
                      \varepsilon_P:D_pMP\longrightarrow P
\]
is an equivalence. This last assertion holds with the cyclic action. The counit is natural, and equivalences of diagrams are detected on underlying objects. The identification with the complex model was needed only to prove the underlying equivalence.

\emph{Mapping out of the nerve.}
Let $\mathcal L_j(Y)=\Gamma(Y_{\et},a^*\mathcal Z_j)$ for $a:Y\to\base k$. For fixed labels $\mathbf n=(n_0\le\cdots\le n_r)$ let $Y_{\mathbf n}$ be the corresponding term of $\BarN_r$. This product of split arrow schemes is separated of finite type. By the universal property of realization in sheaves, Yoneda and Lemma~\ref{lem:cyclic-source},
\begin{align*}
 \Map_{\Sh_{\et}(k)}(|\BarN_\bullet|_{\et},\mathcal L_j)
 &\simeq\Tot_{[r]\in\Delta}\prod_{\mathbf n}\mathcal L_j(Y_{\mathbf n})\\
 &\simeq\Tot_{[r]\in\Delta}\prod_{\mathbf n}
       \Map_{\cts}\bigl(\het(\bar Y_{\mathbf n}),Z_j\bigr)^{h\Z}\\
 &\simeq\Map_{\mathrm{Pro}}(P,Z_j)^{h\Z}\\
 &\simeq\Map(MP,Z_j)^{h\Z}.
\end{align*}
In the third line cyclic homotopy fixed points commute with products and totalizations. Since $Z_j$ is $p$-finite, mapping into it factors through pro-$p$ completion. The defining property of the realized pro-space then gives that line, with the conjugation action on maps. The last step is precomposition with $\varepsilon_P$ followed by adjunction. In particular we have used no commutation of materialization with realization.

All these maps respect truncation. Taking the inverse limit over $j$ gives \eqref{eq:evaluation-space}, since $Z\simeq\holim_j Z_j$ and the mapping space of cyclic diagrams is the homotopy fixed point space for the conjugation action. Restriction to the standard vertex corresponds to evaluation at the basepoint with values in $Z^{h\Z}\simeq\LAB(k)$. Taking fibers there gives the pointed assertion.

\emph{Evaluation.}
Under \eqref{eq:evaluation-space} the chosen cyclic comparison $MP\to Z$ gives \eqref{eq:eval-sheaf}. At each finite stage its restriction to a string scheme is represented by the composite
\[
 \het(\bar Y_{\mathbf n})\longrightarrow\Pi_p(\bar Y_{\mathbf n})
      \longrightarrow P\xrightarrow{\ \varepsilon_P^{-1}\ }D_pMP
      \longrightarrow Z_j,
\]
where the last map is adjoint to $MP\to Z\to Z_j$. Inverting the restriction equivalence of Lemma~\ref{lem:cyclic-source} in the diagram of all strings and truncations supplies the descent paths coherently. Naturality in the scheme is relative to the chosen cyclic comparison. The first map on $X$ in the statement is obtained by evaluating these simplices on global matrices and realizing. This uses the canonical map from the realization of the spaces of sections to the sections of the realization.

\emph{Azumaya algebras and their embeddings.}
At vertex $n$ the invertible arrows form $\PGL_{pl^n}$. The inclusion of their nerve induces a map from the \'etale classifying stack $B\PGL_{pl^n}$ into $|\BarN_\bullet|_{\et}$. This stack classifies $\Az_{pl^n}$, since an Azumaya algebra splits \'etale locally and the automorphism sheaf of a split algebra is the projective linear group. Composition gives $\rho_{n,X}$. Concretely, choose local algebra frames. Their transition matrices in the projective linear group and their products form the simplices of the descent datum.

We can express the coherence for chains without choosing separate splitting covers. In simplicial degree $r$ form the \'etale stack $\mathcal T^{\Az}_r$ of strings of $r$ embeddings of Azumaya algebras of the allowed degrees, with isomorphisms of strings. For a fixed label string $\mathbf n=(n_0,\ldots,n_r)$ its summand is the quotient stack
\[
       \left[\,Y_{\mathbf n}\,\bigg/\,\prod_{i=0}^r\PGL_{pl^{n_i}}\,\right].
\]
Indeed, over the torsor of simultaneous algebra frames the embeddings identify with a string in $Y_{\mathbf n}$, and changes of frame act by conjugation at each vertex. Conversely that torsor and the equivariant map descend the whole string. The description respects composition and identities.

The inclusion of the split nerve induces an equivalence
\[
              |\BarN_\bullet|_{\et}\ \xrightarrow{\simeq}\
                             |\mathcal T^{\Az}_\bullet|_{\et}.
\]
To see this, resolve the quotient stacks by the vertical nerves of their action groupoids. In a fixed vertical degree a horizontal object is a column of projective changes of frame. An embedding between its first entries determines every later embedding by conjugation. Thus the inclusion of constant columns is an equivalence of horizontal categories, with evaluation on the first row as inverse up to natural isomorphism. The components of the isomorphism are the successive products of the projective changes, acting as algebra automorphisms. It is the constant-column inclusion that is simplicial in the vertical direction. Evaluation at the first row need not commute with the first vertical face. Realizing the inclusion in both directions proves the equivalence. On the diagonal of the double nerve, composing across each commuting square gives a retraction to the original nerve. The two ways of composing agree, so this retraction respects the diagonal faces. In particular a vertical change of frame represents the same path as its horizontal automorphism.

Inverting the displayed equivalence and applying \eqref{eq:eval-sheaf} thus recovers the projective-frame construction on isomorphisms. An embedding is a one-simplex of this simplicial stack. A composable sequence gives the corresponding higher simplex, so the resulting paths respect composition, all identifications of the algebras and base change.
\end{proof}

The comparison constructs a coherent section from algebraic data. Proposition~\ref{prop:strict} applies it to diagrams indexed by a cover. Whether a coherent equivalence of two such sections can be realized by a prescribed kind of strict algebraic concordance is a separate question. Section~\ref{sec:primary} identifies the first invariant of \eqref{eq:eval-sheaf}.

\section{Finite fields and Quillen's calculation}\label{sec:quillen}
For a space $T$ with automorphism $u$ write $T^{h u}$ for the homotopy equalizer of $1$ and $u$. The standard matrix algebra supplies a fixed basepoint of $Z$ and hence of its homotopy equalizer.

\begin{theorem}\label{thm:field}
For $r\ge1$ put $k_r=\F_{q^r}$, $Q=q^r$. Then
\[
             \LAB(k_r)\simeq Z^{h\psi^{Q}}.
\]
This space has a single component. For $j\ge1$ its positive-degree groups are
\begin{align*}
 \pi_{2j-1}\LAB(k_r)&\cong\operatorname{coker}(Q^j-1:\F_p\to\F_p),\\
 \pi_{2j}\LAB(k_r)&\cong\ker(Q^j-1:\F_p\to\F_p).
\end{align*}
In particular they are isomorphic, degree by degree, to $K_i(k_r;\Z/p)$ for $i\ge1$.
\end{theorem}
\begin{proof}
The restriction of monodromy to $G_{k_r}$ has generator $F^r$. Apply Lemma~\ref{lem:cyclic} to each $Z_n$, then commute the Postnikov inverse limit with the homotopy equalizer. The path-space model of the latter projects to $Z$ with fiber $\Omega Z$ at the fixed basepoint. Its connecting map on abelian homotopy groups is $F^r_*-1$ up to a simultaneous choice of sign, as follows by taking the two endpoint maps of the path fibration. Its total space is connected since $Z$ is simply connected. The exact sequence and Lemma~\ref{lem:orbit} give the two displayed groups. Each is $\F_p$ if $p\mid Q^j-1$ and zero otherwise.

Quillen's theorem gives $K_0(k_r)=\Z$, $K_{2j}(k_r)=0$ and $K_{2j-1}(k_r)=\Z/(Q^j-1)$ \cite{Quillen}. Define coefficients by the cofiber of multiplication by $p$ on the connective $K$-theory spectrum. Its exact sequence gives the short exact sequence with outer terms $K_i(k_r)/p$ and $K_{i-1}(k_r)[p]$. In each positive degree at most one term is nonzero. The odd groups are the indicated cokernels, and the even groups have the indicated order-$p$ kernels. This proves the degreewise group comparison, including $i=1$. The full zeroth space of $K(k_r)/p$ has $p$ components. Section~\ref{sec:finite-nerve} compares its positive-degree cover with the matrix model after looping and specifies the role of the multiplicative delooping.\end{proof}

The connection with Quillen can also be seen before taking homotopy groups. Let $J_Q=(BU^\wedge_p)^{h\psi^Q}$, with its additive structure. This is the classical completed rank-zero finite-field $K$-theory space by Quillen's Frobenius comparison (see \cite{Quillen} and the additive Brauer-lifting account in \cite[\S\S7--8]{May}). There is an equivalence of underlying pointed spaces
\[
              \Omega\LAB(k_r)\simeq\fib(p:J_Q\to J_Q).
\]
Indeed the translations used in the proof of Lemma~\ref{lem:orbit} are equivariant because the Adams operation is additive and fixes the two integer basepoints. Both looping and the homotopy equalizer commute with taking the homotopy fiber. Applying these facts to the additive $p$-map proves the formula. Thus the two maps $p$ and $\psi^Q-1$ can be imposed in either order at the level of this loop space. This argument does not identify an additional spectrum structure on the unlooped arithmetic moduli space.

For instance $p=3$, $Q=2$ gives zero in degrees one and two. Both degrees three and four give $\Z/3$ since $2^2-1=3$. Quillen's integral $K_3(\F_2)$ accounts for the first group by reduction and the second by the coefficient boundary. At the level of the loop space the degrees shift by one. This explains the distinction between the stable frame fiber of Proposition~\ref{prop:order} and the entire matrix nerve. The unique arithmetic component over the field is represented by $M_p(k_r)$. The positive groups measure its higher symmetries in the completed theory.

\begin{example}[Restriction in adjacent degrees]\label{ex:restriction}
Let $F=\F_Q$ and $F'=\F_{Q^d}$, choose a common algebraic closure, and put $A_j=\F_p(j)$. Arithmetic Frobenius $\Phi$ for $F$ acts on $A_j$ by $Q^j$. Under the identifications of Theorem~\ref{thm:field}, restriction to $F'$ is given by
\[
\begin{aligned}
 \pi_{2j}:&\quad A_j^\Phi\lhook\joinrel\longrightarrow A_j^{\Phi^d},
          &&a\longmapsto a,\\
 \pi_{2j-1}:&\quad A_j/(\Phi-1)A_j\longrightarrow A_j/(\Phi^d-1)A_j,
          &&[a]\longmapsto[(1+\Phi+\cdots+\Phi^{d-1})a].
\end{aligned}
\]
Indeed even-degree classes project to invariant classes in $\pi_{2j}Z$. The boundary identifies odd-degree classes with coinvariants. In the path model, restriction concatenates a path with its successive $\Phi$-translates. Equivalently, a crossed homomorphism taking the value $a$ at $\Phi$ takes the displayed sum at $\Phi^d$. Since $(1+\cdots+\Phi^{d-1})(\Phi-1)=\Phi^d-1$, the formula descends to coinvariants.

Take $F=\F_7$, $F'=\F_{7^3}$, $p=3$, $l=5$ and $j=1$. Both fields have $\pi_1\cong\pi_2\cong\Z/3$. Restriction is an isomorphism on $\pi_2$ and zero on $\pi_1$, since the sum on $A_1$ is multiplication by three. In degree one this also follows directly from determinants. The subgroup $\F_7^\times$ of the cyclic group $\F_{7^3}^\times$ is generated by the $57$th power of a generator, so every element of $\F_7^\times$ becomes a cube. Theorem~\ref{thm:points} gives these same restriction maps on the ordinary matrix nerves.
\end{example}

\section{The determinant and the first Postnikov stage}\label{sec:primary}
We now return to the matrices of Section~\ref{sec:geometry}, allowing any prescribed integer $\nu\ge2$ coprime to $l$ and writing $d_n=\nu l^n$ in this construction. Over a scheme $S$, the category $\catC^{\disc}_{\nu,l}(S)$ has objects $n\ge0$ and its arrows $n\to m$ for $n\le m$ are the $S$-points of $E_{d_n,l^{m-n}}$, treated as a set. We take the standard ordered bases in the source and target. The notation $\fl$ refers to the faithfully flat, locally finitely presented topology. In this topology taking a root of a unit is allowed locally even when its order is divisible by the residue characteristic.

Write $\mathcal H_\nu(S)=H^1_{\fl}(S,\mu_\nu)$. A class is represented by a pair $(L,\theta)$ consisting of a line bundle with a trivialization $\theta:L^{\otimes\nu}\simeq\Oc_S$. Tensor product defines addition. Equivalently take the $\mu_\nu$-torsor of local generators $v$ satisfying $\theta(v^{\otimes\nu})=1$. If $\nu$ is invertible on $S$ one can use the étale topology \cite[Tags 03PK and 040Q]{Stacks}.

For an arrow $f:n\to m$ put $L_f=\det W_f$. Evaluation in Lemma~\ref{lem:mult} gives $\theta_f:L_f^{\otimes d_n}\simeq\Oc_S$. Thus
\begin{equation}\label{eq:normalized-det}
 b(f)=[(L_f^{\otimes l^n},\theta_f)],\qquad
 c(f)=l^{-m}b(f)\quad\text{in }\mathcal H_\nu(S).
\end{equation}
The group is killed by $\nu$, so $l^{-m}$ is the inverse of $l^m$ modulo $\nu$.

\begin{proposition}[The characteristic map]\label{prop:char}
The assignment $c$ is additive under composition. The underlying torsors and their composition isomorphisms define a characteristic map to $B^2\mu_\nu$ in flat sheaves of spaces, and hence a map
\[
 B\catC^{\disc}_{\nu,l}(S)\longrightarrow\mathcal D_\nu(S).
\]
We denote by $\kappa_\nu$ the version with the sign on $\mu_\nu$ chosen so that its value on $\End(E)$ for a rank-$\nu$ bundle $E$ is the Kummer boundary $\delta_\nu(\det E)$.
\end{proposition}
\begin{proof}
Let $f:n\to m$ and $g:m\to h$, with $r=l^{m-n}$ and $s=l^{h-m}$. The determinant of $W_{gf}\cong W_f\otimes W_g$ is $L_f^{\otimes s}\otimes L_g^{\otimes r}$. Locally framed, the composite evaluation matrix is $C(B\otimes I_s)$, of determinant $\det(C)\det(B)^s$. Thus the identifications of lines respect the trivializations and
\[
 b(gf)=s b(f)+b(g),\qquad c(gf)=c(f)+c(g).
\]
In particular $c$ vanishes on the standard embeddings.

At the level of torsors, an exponent acts by extension of the structure group along the corresponding power map $\mu_\nu\to\mu_\nu$. This implements the normalization modulo $\nu$ without a choice of local roots. The determinant isomorphism supplies an isomorphism between the normalized torsor of the composite and the contracted product of the two normalized torsors. For three arrows with frames $B,C,D$ both composites come from the determinant of the same evaluation matrix, using the ordered tensor bases. Frame changes respect these identities, and identity matrices give the unit. These are the composition and unit coherences of a map of nerves to the delooping of the Picard groupoid of $\mu_\nu$-torsors. Flat stackification gives the displayed target. All constructions commute with base change.

At the size-$\nu$ vertex the determinant-one lifts of a projective matrix form the pullback of the $\mu_\nu$-torsor $\SL_\nu\to\PGL_\nu$. Here the torsor is taken in the fppf topology. After choosing a local linear lift $B$, adjoining a root of $z^\nu=(\det B)^{-1}$ is finite faithfully flat and produces a determinant-one lift. When $\nu$ is invertible this is an \'etale torsor, giving in characteristic zero the case $t=1$ of Proposition~\ref{prop:cover}. No \'etaleness is needed at primes dividing $\nu$. Take transition matrices $B_{ij}$ for $E$, with $B_{ij}B_{jh}=B_{ih}$, and choose $u_{ij}$ with $u_{ij}^{\nu}=\det B_{ij}$ locally in the flat topology. The product of the lifts $B_{ij}/u_{ij}$ on a triple overlap differs from $B_{ih}/u_{ih}$ by $(u_{ij}u_{jh}/u_{ih})^{-1}$. Taking the inverse band converts this to the Kummer cocycle of $\det E$. This specifies $\kappa_\nu$. On loop groups the same global change of sign preserves the isomorphism assertion.
\end{proof}

The homotopy groups of the primary section space at its neutral section are
\begin{equation}\label{eq:primary-degree}
 \pi_i\mathcal D_\nu(S)=H^{2-i}_{\fl}(S,\mu_\nu),\qquad 0\le i\le2 .
\end{equation}
Indeed $B^2\mu_\nu$ represents degree-two cohomology and looping commutes with sections. An object of the primary theory has a degree-two class, a loop has a torsor class in degree one, and an automorphism of the identity loop is a section of $\mu_\nu$.

\begin{proposition}[The first stage of evaluation]\label{prop:first-stage}
Let $\nu=p\nmid lq$. With the sign convention of Proposition~\ref{prop:char}, the determinant identifies $\mathcal Z_3$ with $K(\mu_p,2)$ on $k_{\et}$. There is a homotopy-commutative triangle of \'etale sheaves
\[
\begin{matrix}
 |\BarN_\bullet|_{\et}&\xrightarrow{\ \evmat\ }&\LAB\\
 &\searrow{\scriptstyle\kappa_p}&\big\downarrow{\scriptstyle\operatorname{pr}_3}\\
 &&\mathcal D_p .
\end{matrix}
\]
Here $\operatorname{pr}_3$ takes the third geometric Postnikov stage before taking sections, and $\mathcal D_p(X)\simeq\Gamma(X_{\et},K(\mu_p,2))$.
\end{proposition}
\begin{proof}
Over the complex numbers restrict the signed characteristic map to $BPU(p)$ at vertex zero. The central extension $SU(p)\to PU(p)$ makes the induced map $\pi_2 BPU(p)\to\mu_p$ an isomorphism up to the specified sign, by the homotopy exact sequence. Hence the characteristic map on the whole nerve is surjective on $\pi_2$. Proposition~\ref{prop:rankcheck} and Lemma~\ref{lem:orbit} show that this group has order $p$ and that $\pi_1$ and $\pi_3$ vanish. The class thus gives the entire third truncation.

The class is defined on the frame resolution over the Witt ring, where $\mu_p$ is finite \'etale. Pulling back the determinant torsors and their multiplication isomorphisms commutes with the two base changes in Lemma~\ref{lem:specialization}. This transfers the calculation to the geometric special fiber. The same torsors are defined over $k$, so the geometric class is cyclically equivariant for the action $\zeta\mapsto\zeta^q$ on $\mu_p$. Transport it by Theorem~\ref{thm:compar} and factor through $\tau_{\le3}Z$. It gives an equivalence of pointed cyclic diagrams $Z_3\simeq K(\mu_p(\bar k),2)$. Lemma~\ref{lem:cyclic} extends this equivalence to the indicated continuous local systems.

To verify the triangle, restrict both composites to a fixed string scheme $Y$ of Theorem~\ref{thm:evaluation}. Under \eqref{eq:cyclic-source} for the third stage, both give the same geometric determinant torsor data with their Frobenius identifications. For the upper route this is the defining cocone of evaluation followed by the geometric characteristic class. For the diagonal route it is base change of the algebraic characteristic class. These identifications are natural for every simplicial operator by the determinant identities of Proposition~\ref{prop:char}. Equivalently the two maps correspond to the same cyclic determinant map under the finite-stage equivalence used to prove \eqref{eq:evaluation-space}. This gives the homotopy in the statement. The \'etale and flat descriptions agree since $p$ is invertible on $X$ \cite{Stacks,CTS}.
\end{proof}

\section{Low cohomological dimension and actual matrix representatives}\label{sec:curves}
Write $H^i(X,A)$ for \'etale cohomology on $X$. A pullback of the standard point gives a basepoint for the tower over every $X$. We use the sign of the first Chern class for which the Kummer image of $\Oc(1)$ is the positive generator on the geometric projective line.

Taking a geometric Postnikov stage precedes taking sections in Proposition~\ref{prop:first-stage}. A bound on cohomological dimension tells us when passing to that stage preserves the components of the section space.

\begin{proposition}\label{prop:low}
If $X/k$ has \'etale $p$-cohomological dimension at most three, projection to the first nonzero Postnikov stage gives a natural bijection of pointed sets
\[
                   \pi_0\LAB(X)\xrightarrow{\ \simeq\ }H^2(X,\mu_p).
\]
\end{proposition}
\begin{proof}
Proposition~\ref{prop:first-stage} identifies the third stage with $K(\mu_p,2)$ and fixes its generator. Its section space has components $H^2(X,\mu_p)$ by \eqref{eq:primary-degree}.

For a lift of a fixed section through a nonzero stage in degree $m\ge4$, the fiber is a torsor for the sheaf $K(A,m)$, with $A=\F_p(m/2)$. There is no action by a geometric fundamental group because $Z$ is simply connected. The class of that torsor lies in $H^{m+1}(X,A)$. After a lift is chosen its space of choices is the space of sections of $K(A,m)$, with homotopy groups $H^{m-i}(X,A)$ in degrees $0\le i\le m$. This is the usual Postnikov obstruction construction obtained by pulling back the classifying map for the next stage and choosing a nullhomotopy. The obstruction and the component ambiguity both vanish by the dimension bound. In degree four, $H^3(X,A)$ can still contribute to the fundamental group of the lift space. Odd geometric stages are equivalences. At every subsequent nonzero stage ($m$ even, $m\ge6$), both $H^m(X,A)$ and $H^{m-1}(X,A)$ vanish. The fiber is connected and simply connected, so the maps on fundamental groups of section spaces are isomorphisms from then on. Thus their tower is eventually constant on $\pi_1$ at any chosen sequence of lifts. The homotopy inverse limit introduces no $\lim^1\pi_1$ ambiguity. Every third-stage section lifts successively and determines exactly one component in the limit.\end{proof}

\begin{lemma}[The determinant of a matrix representative]\label{lem:det}
Let $E$ be a vector bundle of rank $pl^n$ on a $k$-scheme $X$. For the section obtained from its projective frames one has
\begin{equation}\label{eq:end-det}
  \operatorname{pr}_3\bigl[\rho_{n,X}(\End(E))\bigr]
       =l^{-n}\delta_p(\det E)\quad\text{in }H^2(X,\mu_p).
\end{equation}
In particular the factor is one at the prescribed rank $p$. More generally at that rank a degree-$p$ Azumaya algebra maps to the signed obstruction to lifting its projective frames through $\SL_p\to\PGL_p$.
\end{lemma}
\begin{proof}
Theorem~\ref{thm:evaluation} supplies the section independently of any dimension bound. Proposition~\ref{prop:first-stage} reduces the computation to the algebraic characteristic map. At $n=0$, the signed central extension and the calculation with lifts in Proposition~\ref{prop:char} prove both assertions.

For arbitrary $n$, choose local linear transition matrices $B_{ij}$ for $E$. Each such matrix frames the multiplicity line for $\operatorname{Ad}(B_{ij})$. In that frame the trivialization of its $pl^n$-th power has value $\det B_{ij}$. Thus the torsor of $b$ in \eqref{eq:normalized-det} uses the $l^n$-th tensor power of this frame and a scalar $t$ with $t^p\det B_{ij}=1$. The inverse band gives the ordinary $p$-th roots of $\det B_{ij}$. Their defect on triple intersections is the Kummer cocycle for $\det E$. Normalization from $b$ to $c$ multiplies the class by $l^{-n}$, proving \eqref{eq:end-det}. The calculation uses only $p$-th roots, even if the characteristic divides $l$.

Replacing $E$ by $E\otimes L$ changes its determinant by $L^{pl^n}$ and leaves the class unchanged. Replacing it by $E^{\oplus l}$ multiplies the determinant class by $l$ and replaces $n$ by $n+1$. The two changes cancel, as required by the standard embedding.
\end{proof}

\begin{corollary}[An embedding obstruction]\label{cor:obstruction}
Suppose $E$ and $E'$ have respective ranks $pl^n$ and $pl^m$, with $n\le m$. A unital embedding $\End(E)\to\End(E')$ implies that
\[
               \det E'\otimes(\det E)^{-l^{m-n}}
                       \ \in\ p\Pic(X).
\]
\end{corollary}
\begin{proof}
The embedding gives a path by Theorem~\ref{thm:evaluation}. Equating the two classes in \eqref{eq:end-det} and using the Kummer injection $\Pic(X)/p\hookrightarrow H^2(X,\mu_p)$ proves the assertion. Equivalently, evaluation gives $E'\cong E\otimes W$ with $W$ of rank $l^{m-n}$, and the line displayed above is $(\det W)^{pl^n}$.
\end{proof}

\begin{theorem}[Classification and realization on a curve]\label{thm:curve}
Let $C/k$ be a smooth projective geometrically connected curve. There is a natural bijection
\begin{equation}\label{eq:curve}
    \pi_0\LAB(C)\ \cong\ H^2(C,\mu_p)\ \cong\ \Pic(C)/p\Pic(C).
\end{equation}
Every class is represented by a global algebra of degree $p$. In particular $L\mapsto\End(L\oplus\Oc_C^{p-1})$ realizes the inverse map on components. Two such representatives give the same arithmetic coherent class exactly when the quotient of their line bundles is a $p$-th power in $\Pic(C)$.
\end{theorem}
\begin{proof}
In this section $k=\F_q$ and $p\nmid lq$. The geometric curve has $p$-cohomological dimension at most two. Hochschild--Serre and $\operatorname{cd}_p k=1$ give the bound three over $k$. Proposition~\ref{prop:low} applies. For clarity, recall the vanishing of $\Br(C)$ \cite[Thm.~4.5.1(v)]{CTS}. On $\bar C$ the Brauer group injects into that of its function field, which vanishes by Tsen. The Hochschild--Serre sequence for $\Gm$ and $\Br(k)=0$ inject $\Br(C)$ into $H^1(k,\Pic(\bar C))$. The degree sequence has kernel $J(\bar k)$ for the Jacobian $J$ and quotient $\Z$. Lang's theorem gives $H^1(k,J)=0$ and continuity gives $H^1(k,\Z)=0$. Hence $H^1(k,\Pic(\bar C))=0$. By the Kummer sequence for $p$ invertible on $C$ \cite[Tag 03PK]{Stacks},
\[
  0\longrightarrow\Pic(C)/p\longrightarrow H^2(C,\mu_p)
       \longrightarrow\Br(C)[p]\longrightarrow0.
\]
This proves \eqref{eq:curve}. For any $L$ in the Picard group, $E=L\oplus\Oc_C^{p-1}$ has determinant $L$. Lemma~\ref{lem:det} computes its class. Surjectivity of the Kummer map on this curve supplies the claimed global representatives, and its injectivity modulo $p$ supplies the criterion for equality.\end{proof}

\begin{example}[The projective line]
On $\mathbb P^1_k$ the answer is $\Z/p$, generated by the class in the introduction. Its Brauer class is zero. Degrees of line bundles give all $p$ classes, and the same distinction survives over $\bar k$. When $q\not\equiv1\pmod p$, $\pi_2(Z^{h\psi^q})=0$ by Theorem~\ref{thm:field}. In contrast the arithmetic projective line still has $p$ classes. For instance the Kummer class of $\Oc(1)$ is defined over $k$, since the line itself is. This demonstrates why one cannot simply map the geometric projective line into a constant target $Z^{h\psi^q}$ in place of \eqref{eq:variety}.
\end{example}

\begin{example}[Three nontrivial forms of the trivial geometric class]\label{ex:eight}
Set $p=2$, take any odd $l\ge3$, and let $E/\F_3$ be the elliptic curve $y^2=x^3-x$. The cubic has three distinct roots and its projective Weierstrass model is smooth. For each $x\in\F_3$ the right side is zero, so the group consists of $O$ at infinity and $(0,0),(1,0),(2,0)$. The involution $(x,y)\mapsto(x,-y)$ fixes every point. Consequently $E(\F_3)\cong(\Z/2)^2$. The origin splits the degree map on $\Pic(E)$, and $P\mapsto\Oc(P-O)$ identifies $E(\F_3)$ with its degree-zero subgroup. Theorem~\ref{thm:curve} gives
\[
  \pi_0\mathsf{LAB}^{\mathrm{ar}}_{2,l}(E)\cong(\Z/2)^3.
\]
Explicit representatives use $L=\Oc(eO)\otimes\Oc(P-O)$ with $e=0,1$ and $P$ one of the four rational points. Over $\bar k$, multiplication by $2$ is surjective on the geometric elliptic curve. The degree-zero parts of all these $L$ become squares. Over the geometric curve the argument of Proposition~\ref{prop:low} and Kummer still applies (Tsen gives the Brauer vanishing). Only the two degree parities remain. Precisely four arithmetic classes, including the trivial one, lie over the trivial geometric component.
\end{example}

\section{The fundamental group of the discrete embedding category}\label{sec:discrete}
We return to actual embeddings over a commutative ring $\Lambda$, with general prescribed size $\nu$ as in Section~\ref{sec:primary}. We write $\catC^{\disc}_{\nu,l}(\Lambda)$ and $\mathcal D_\nu(\Lambda)$ for evaluation at $\base\Lambda$. A loop based at the standard matrix algebra is a zigzag of embeddings, modulo the relations coming from compositions. The determinant of Section~\ref{sec:primary} measures such a zigzag. Completeness requires identifying the conjugations that disappear when the arrows are inverted.

\begin{theorem}\label{thm:integralloops}
Let $\Lambda$ be a field or the ring of integers of a number field. At the standard object $M_\nu(\Lambda)$, the determinant induces a natural isomorphism
\[
     \pi_1 B\catC^{\disc}_{\nu,l}(\Lambda)\xrightarrow{\sim} H^1_{\fl}(\Lambda,\mu_\nu).
\]
Here $B\catC^{\disc}_{\nu,l}(\Lambda)$ means the ordinary nerve realized \emph{after} taking $\Lambda$-points. Its objects are split matrix algebras, and the standard embeddings connect all of them.
\end{theorem}
\begin{proof}
First consider arrows from $M_\nu(\Lambda)$ to $M_{\nu t}(\Lambda)$. They amount to a rank-$t$ projective module $W$ with an isomorphism $e:\Lambda^\nu \otimes W\cong \Lambda^{\nu t}$, up to isomorphism on $W$. At this fixed target, conjugacy under $\SL_{\nu t}(\Lambda)$ is classified by the pair $(\det W,\det e)\in \mathcal H_\nu(\Lambda)$. Indeed projectives of a given positive rank over a Dedekind domain are determined by their determinant (Steinitz classification). Any prescribed isomorphism of determinant lines can be induced by an isomorphism of the modules, by scaling a line summand. If the determinant trivializations match, the resulting intertwiner in the target has determinant one. Conversely realize any $(L,\theta)$ by $W=L\oplus \Lambda^{t-1}$. Its $\nu$-fold sum is free because its determinant is trivial. Choose an isomorphism with $\Lambda^{\nu t}$ and adjust it by a unit to obtain $\theta$. The same argument over a field uses vector spaces. Forgetting the trivialization recovers the $\GL$-orbit invariant $[L]\in\Pic(\Lambda)[\nu]$. For $t=1$ this is the classical outer-automorphism calculation \cite[Thm.~15]{RZ}.

The fundamental groupoid of the nerve is obtained by inverting every arrow. We show that determinant-one conjugations become identities in this groupoid. At a stage of size $\nu t$, $t=l^m\ge3$, conjugation by $I_\nu \otimes h$ fixes the standard arrow from $M_\nu$, so it becomes the identity after that arrow is inverted. Index rows and columns by $(i,j)$ in the ordered tensor basis. Take $h=I+a e_{12}$ for $a\in \Lambda$. The commutator of $I_\nu \otimes h$ and $I+e_{(1,2),(1,3)}$ is $I+a e_{(1,1),(1,3)}$. Hence conjugation by this elementary matrix dies as well. Conjugating by permutation matrices yields all elementary matrices. They generate $\SL_{\nu t}(\Lambda)$ over a field and, for $\nu t\ge3$, over a ring of integers by Bass--Milnor--Serre \cite[Cor.~4.3(a)]{BMS}. A determinant-one conjugation at an earlier stage extends by tensoring its matrix with an identity matrix. It still has determinant one at the larger stage. Inverting the standard arrow proves the assertion at every stage.

Write $j_n:0\to n$ for the standard arrows. The loops $j_m^{-1}f j_n$, with $f:n\to m$, generate the vertex group at $0$, by inserting $j_i j_i^{-1}$ between successive edges of a loop. Since the normalized determinant is surjective already on automorphisms at $0$, take an automorphism $a$ of $M_\nu(\Lambda)$ with $c(a)=c(f)$. Both $fj_n$ and $j_ma$ have the same source and target and the same unnormalized pair because $c(j_i)=0$ and $l$ acts invertibly on $\mathcal H_\nu(\Lambda)$. By the orbit assertion they differ by determinant-one conjugation. Thus $j_m^{-1}f j_n=a$ in the groupoid. An automorphism at $0$ with zero pair is itself determinant-one conjugation and hence disappears. The isomorphism is natural under change of scalars. The proof applies to $c$ and hence also for $\kappa_\nu$ with the sign of Proposition~\ref{prop:char}.
\end{proof}

For a unit $u\in\Lambda^\times$ take $g=\operatorname{diag}(u,1,\ldots,1)$ and $f=\operatorname{Ad}(g)$ at the size-$\nu$ vertex. The free multiplicity line is generated by the intertwiner $g$. Writing a local frame as $v=tg$, one obtains $\theta_f(v^{\otimes\nu})=ut^\nu$. The right torsor defining $c(f)$ therefore has equation $t^\nu=u^{-1}$. Inverting the band identifies $\kappa_\nu(f)$ with the root torsor of $u$. Thus $\kappa_\nu$ sends this loop to $[u]\in\Lambda^\times/(\Lambda^\times)^\nu$. The same convention gives $+\delta_\nu(\det E)$ on $\End(E)$ in Proposition~\ref{prop:char}.

\begin{remark}[Stabilizing a fixed-source embedding]
Under tensoring the target with $I_l$, the multiplicity module becomes $W_f^{\oplus l}$. The $\GL$-orbit invariant is therefore multiplied by $l$ on $\Pic(\Lambda)[\nu]$. Coprimality makes this an automorphism. The argument with elementary matrices in Theorem~\ref{thm:integralloops} accounts for the additional relations arising from arbitrary strings of arrows.
\end{remark}
\begin{corollary}[Comparison on loops over a finite field]\label{cor:degree-one}
For $p\nmid lq$, the characteristic maps identify both $\pi_1 B\catC^{\disc}_{p,l}(\F_q)$ and $\pi_1\LAB(\F_q)$, at the standard objects, with $H^1(\F_q,\mu_p)=\F_q^\times/(\F_q^\times)^p$.
\end{corollary}
\begin{proof}
The discrete assertion follows from Theorem~\ref{thm:integralloops} and Kummer theory. On the completed side, Proposition~\ref{prop:first-stage} is Frobenius equivariant and induces an isomorphism on geometric $\pi_2$. For the homotopy equalizer over $\F_q$, the exact sequence in Theorem~\ref{thm:field} identifies $\pi_1$ with the cokernel of Frobenius minus the identity on that group. Naturality therefore gives an isomorphism on $\pi_1$ of sections. By \eqref{eq:primary-degree} the group is $H^1(\F_q,\mu_p)$. The group has order $p$ if $p\mid q-1$ and is trivial otherwise.
\end{proof}

\section{The ordinary matrix nerve over a field}\label{sec:finite-nerve}

Let $F$ be a field, let $\nu\ge1$ be the prescribed rank, and assume
$(\nu,l)=1$. Write
\[
 X_{\nu,l}(F)=B\catC^{\disc}_{\nu,l}(F),\qquad R_F=K(F)[1/l],
 \qquad T_F=Y_0(R_F).
\]
Here $K(F)$ is connective algebraic $K$-theory, with addition and multiplication induced by direct sum and tensor product. In particular $\pi_0R_F=\Z[1/l]$. The notation for rank components, units and their homotopy quotient is that of Section~\ref{sec:top}. All matrices in $X_{\nu,l}(F)$ have entries in $F$ and each set of arrows has the discrete topology.

\begin{theorem}[The discrete rank-section theorem]\label{thm:discrete-rank}
The multiplicity module and its evaluation give a natural weak equivalence of pointed spaces
\[
     \alpha_F:X_{\nu,l}(F)\ \xrightarrow{\ \simeq\ }\
       \PP_\nu(R_F)=Y_\nu(R_F)\hquot U(R_F).
\]
Its projection to $BU(R_F)$ classifies the normalized multiplicity units. There is a natural equivalence of underlying pointed spaces
\[
       \Omega X_{\nu,l}(F)\simeq\fib(\nu:T_F\longrightarrow T_F).
\]
The map in the fiber is additive multiplication by $\nu$.
\end{theorem}

An embedding $f:n\to m$ supplies the rank-one unit $l^{-(m-n)}[W_f]$ and the evaluation carrying the point $l^{-n}[F^{\nu l^n}]$ to $l^{-m}[F^{\nu l^m}]$. This is the discrete version of \eqref{eq:path}. Lemma~\ref{lem:mult} gives compatibility for strings of any length. The issue in the theorem is whether these paths and their compatibilities retain the full homotopy type. We give the stabilization argument, including its effect on local coefficients.

\subsection*{Tensoring with a multiplicity space}
Use the groupoid of finite-dimensional $F$-vector spaces and linear isomorphisms, taking a small skeleton. Let $\mathcal S$ be its full subgroupoid on dimensions $l^b$ for $b\ge0$, and let $\mathcal V_\nu$ be its full subgroupoid on dimensions $\nu l^n$. Set $M=B\mathcal S$ and $V_\nu=B\mathcal V_\nu$. Tensor product makes $M$ a homotopy commutative monoid acting on $V_\nu$ on the right. The notation $V_\nu\hquot M$ denotes the realization of the two-sided action bar. Its degree-$r$ space is $V_\nu\times M^r$. The associativity and symmetry isomorphisms are those of vector spaces. One may use ordered tensor words to make associativity strict.

\begin{lemma}\label{lem:discrete-bar}
There is a natural equivalence $X_{\nu,l}(F)\simeq V_\nu\hquot M$.
\end{lemma}
\begin{proof}
For each horizontal degree $r$ take the groupoid of strings of $r$ embeddings of endomorphism algebras. A vertical isomorphism between strings is a tuple of linear isomorphisms of their vertex spaces whose conjugations intertwine the embeddings. Take the vertical nerve as well. In vertical degree $s$, a horizontal object is a column of $s$ linear isomorphisms. A horizontal arrow of columns is determined by its embedding in the first row, since the remaining embeddings are obtained by conjugation. Evaluation on the first row thus gives an equivalence of horizontal categories, with inverse up to isomorphism the constant columns. More precisely, the inclusion of constant columns is simplicial in $s$ and is an equivalence on each horizontal classifying space. Double realization recovers $X_{\nu,l}(F)$.

For a second description, decorate each arrow with a multiplicity space $W_i$ and an evaluation $V_{i-1}\otimes W_i\cong V_i$ inducing the prescribed embedding. Over a given arrow these choices form a contractible groupoid because any two choices have a unique intertwining isomorphism of multiplicity spaces. Forgetting them gives an equivalence of the groupoids of strings. Use the standard-string inclusion of Proposition~\ref{prop:rankcheck} over $F$. It takes $(V_0,W_1,\ldots,W_r)$ to the successive standard products. In the chosen ordered bases this inclusion commutes strictly with the first face and with every other bar operator. The partial evaluations give a degreewise natural isomorphism from the standardization to the original decorated string. Inverting the inclusion on realization identifies the decorated model with the action bar.
\end{proof}

\subsection*{Stabilization with local coefficients}
In the multiplicative monoid of $R_F$ and its rank components put
\[
 M'=\coprod_{z\in\Z}Y_{l^z}(R_F),\qquad
 V'_\nu=\coprod_{z\in\Z}Y_{\nu l^z}(R_F).
\]
The first monoid is grouplike. The vector-space construction gives compatible maps $M\to M'$ and $V_\nu\to V'_\nu$. The ranks in $V'_\nu$ are a single free orbit of the component group $\pi_0M'=\Z$. Restriction to the rank-$\nu$ component consequently gives
\begin{equation}\label{eq:rank-orbit}
              V'_\nu\hquot M'\simeq Y_\nu(R_F)\hquot U(R_F).
\end{equation}
Indeed the latter action groupoid is the full subgroupoid on the indicated component, and translation by the unit of rank $l^z$ reaches every other component.

Let $V_{\nu,\infty}$ be the mapping telescope of left tensoring $V_\nu$ with $F^l$. This commutes with the right multiplicity action by associativity. There is an $M$-equivariant map
\[
                    V_{\nu,\infty}\longrightarrow V'_\nu
\]
which in telescope stage $s$ multiplies the vector-space class by $l^{-s}$. Stage compatibilities use the standard identification of tensoring with $F^l$ with the $l$-fold direct sum. The scalars $l^{-s}$ are powers of the inverse of the integer $l$ in the localized coefficient ring.

\begin{lemma}\label{lem:discrete-acyclic}
On each component the telescope map is acyclic. More precisely, it induces an isomorphism on homology with every local coefficient system pulled back from the target, and is surjective on fundamental groups.
\end{lemma}
\begin{proof}
Fix the component indexed by $z=n-s$. In a cofinal tail its source is the telescope of $B\GL_{d_s}(F)$, $d_s=\nu l^{z+s}$, with transition the $l$-fold block sum up to change of basis. It is a classifying space of the direct limit group. The induced map on fundamental groups is the localized determinant
\[
        \varinjlim_s\GL_{d_s}(F)\ \longrightarrow\
                   K_1(F)[1/l]=F^\times\otimes_\Z\Z[1/l].
\]
Here and below localization of a multiplicatively written abelian group is taken as an abelian group. The determinant maps at finite stages are onto and the transition on determinants is $u\mapsto u^l$. At an individual stage the kernel of the map to the \emph{localized} determinant group is
\[
  \det^{-1}\{u\in F^\times:\ u^{l^b}=1\ \text{for some }b\ge0\}.
\]
For example, with $F=\F_7$ and $l=2$, a matrix of determinant $-1$ lies in this kernel. After one transition its determinant is $1$. In general $b$ transitions move any matrix in the displayed kernel into the special linear group. Conversely every special linear matrix has trivial localized determinant. It follows that the kernel on the direct limit is exactly $\varinjlim_s\SL_{d_s}(F)$.

It suffices to compare homology on the covers corresponding to this kernel and to the trivial subgroup of the target. The connected source cover is aspherical, with fundamental group $\varinjlim_s\SL_{d_s}(F)$. The inclusions of the special linear groups lift to this cover, with the standard basepoints. Their telescope is also aspherical and the induced map is an isomorphism on fundamental groups, so it models this cover. On the target side, before localizing, let $\widetilde Y_{d_s}$ be the universal cover of $Y_{d_s}(K(F))$, based over the standard vector space. Lift the $l$-fold sum maps using these basepoints. The telescope of the lifted maps is simply connected and has homotopy groups $K_i(F)[1/l]$ for $i\ge2$. The stage maps to the localized rank component lift and identify this telescope with its universal cover, by the homotopy group criterion.

At a fixed stage the comparison on covers is $B\SL_{d_s}(F)\to\widetilde Y_{d_s}$. Its integral homology map is an isomorphism in a range tending to infinity with $d_s$. Indeed the stable $K$-theory component is $B\GL_\infty(F)^+$ after additive translation. The universal-cover comparison $B\SL_\infty(F)\to\widetilde{B\GL_\infty(F)^+}$ is a homology equivalence by acyclicity of Quillen's plus map and $\SL_\infty(F)=E_\infty(F)$ \cite[Ch.~IV, \S1]{Weibel}. Ordinary block stabilization $\SL_d(F)\to\SL_\infty(F)$ is homologically stable over a field, including $\F_2$ \cite{vdK}, \cite[\S5.3]{RWW}. This uses ordinary stability to bound each stage comparison. The maps between the stages themselves are $l$-fold sums. Their compatibility with the comparisons follows from functoriality of direct sum in $K(F)$. Homology commutes with the telescope, so the comparison of covers is a homology equivalence in all degrees.

For a CW model let $\pi$ be the fundamental group of the target component. The relative cellular chain complex of the comparison of the two covers is a bounded-below acyclic complex of free $\Z[\pi]$-modules. It is chain contractible by successively splitting at its lowest nonzero degree. Tensoring with any coefficient module preserves acyclicity. This proves the local coefficient assertion.
\end{proof}

\begin{proof}[Proof of Theorem~\ref{thm:discrete-rank}]
The map from $V_\nu\hquot M$ to $V_{\nu,\infty}\hquot M$ is an equivalence. Indeed the latter is the telescope of the induced endomorphism of the action bar. Under Lemma~\ref{lem:discrete-bar} it is left tensoring each algebra and arrow by the identity on $F^l$. The embeddings $a\mapsto I_l\otimes a$ give a natural transformation from the identity to this endofunctor. Its realization is homotopic to the identity. The telescope of these equivalences is equivalent to its first stage.

The next map $V_{\nu,\infty}\hquot M\to V'_\nu\hquot M$ is a homology equivalence for all local systems from the target. In bar degree $r$ it is the product of the map of Lemma~\ref{lem:discrete-acyclic} with $M^r$. Products preserve the cover criterion for acyclicity (or use the homology spectral sequence for projection onto $M^r$). The skeletal filtration of the derived bar, with the restriction of the chosen coefficient system in each degree, now gives the assertion on realization.

To change the acting monoid, first use the case $\nu=1$ of the telescope lemma. The homotopy commutative monoid $M$ has component monoid $\mathbb N$ generated by the class of $F^l$. The group-completion theorem identifies the homology of $\Omega BM$ with the homology of its telescope in that generator \cite{McDS}. By Lemma~\ref{lem:discrete-acyclic} this is the homology of $M'$, via the map induced by vector spaces. Thus $\Omega BM\to M'$ is a homology equivalence, and is an isomorphism on components. Connected components of grouplike homotopy commutative $H$-spaces are simple, so the homological Whitehead theorem gives a weak equivalence on each. It follows that $BM\to BM'$ is an equivalence. Every element of $M$ and of $M'$ acts on $V'_\nu$ by a homotopy equivalence. The projection of each action bar to its monoid's classifying space therefore has homotopy fiber $V'_\nu$ (the homotopy fiber lemma for a bar construction, or the homotopy colimit of this local system). Comparing the two projections gives $V'_\nu\hquot M\simeq V'_\nu\hquot M'$.

Combining these maps with \eqref{eq:rank-orbit} gives $\alpha_F$. In a component with vertex exponent $n$, transport to rank $\nu$ multiplies the section by $l^{-n}$. This identifies the map on arrows with the normalized evaluation above. In particular the whole construction respects field embeddings. It is a homology equivalence for every local system on the target. For connected spaces this implies surjectivity on fundamental groups, because the degree-zero comparison for the regular coefficient system counts the cosets of the image. The corresponding connected cover of the source is homology equivalent to the universal cover of the target and has $H_1=0$. Its fundamental group, the kernel on $\pi_1$, is therefore perfect. For $\nu\ge2$ the source group is abelian by Theorem~\ref{thm:integralloops}, so this kernel is trivial. For $\nu=1$ the source category even has an initial object $F$. The universal covers are now simply connected and homology equivalent, and Whitehead's theorem finishes the proof of the first equivalence.

Finally, in the action fibration $Y_\nu(R_F)\to\PP_\nu(R_F)\to BU(R_F)$ the orbit of the basepoint is $u\mapsto \nu u$. Translation by $-1$ and $-\nu$ on the respective additive rank components identifies this with $x\mapsto\nu x$ on $T_F$. Its homotopy fiber is the loop space of the middle term. This proves the stated pointed-space identification.
\end{proof}

The loop formula has a precise interpretation in terms of coefficients. Put $E=\tau_{\ge1}R_F$, so $\Omega^\infty E=T_F$, and write $E/\nu$ for the cofiber of $\nu$ on $E$. Because $\Omega^\infty$ preserves homotopy fibers, Theorem~\ref{thm:discrete-rank} gives
\[
             \Omega X_{\nu,l}(F)\simeq
                    \Omega^\infty\bigl(\Sigma^{-1}(E/\nu)\bigr).
\]
Indeed $\fib(\nu:E\to E)\simeq\Sigma^{-1}(E/\nu)$. The cofiber of $E/\nu\to R_F/\nu$ is $H(\Z[1/l]/\nu)$, since $\Z[1/l]$ is torsion-free. Hence $E/\nu$ is the positive-degree cover of $R_F/\nu$. This explains both the shift by one on looping and the absence of a rank group in the connected matrix nerve. In particular, for $i\ge2$ the resulting isomorphism $\pi_i X_{\nu,l}(F)\cong K_i(F;\Z/\nu)$ holds over every field under consideration. As $(l,\nu)=1$, multiplication by $l$ is invertible on the kernel and cokernel terms of the coefficient exact sequence. This permits removal of $[1/l]$. In degree one the unlooped action fibration gives an isomorphism of groups $\pi_1 X_{\nu,l}(F)\cong K_1(F)/\nu$, since $U(R_F)$ is connected and its orbit map on $\pi_1$ is multiplication by $\nu$. This is also $K_1(F;\Z/\nu)$ because $K_0(F)$ is torsion-free. The comparison of loop spaces here is one of underlying pointed spaces. Delooping it would require compatibility with loop multiplication.

\subsection*{The finite-field calculation}
\begin{corollary}\label{cor:finite-discrete}
For $F=\F_Q$ the ordinary nerve is connected. For every $j\ge1$ its homotopy groups in degrees $2j-1$ and $2j$ are cyclic of order $\gcd(\nu,Q^j-1)$. More intrinsically, for $A_j=K_{2j-1}(F)[1/l]$ they are
\[
          \pi_{2j-1}X_{\nu,l}(F)\cong A_j/\nu A_j,\qquad
          \pi_{2j}X_{\nu,l}(F)\cong A_j[\nu].
\]
They agree degree by degree in positive degrees with $K_i(F;\Z/\nu)$. The plus-construction on $X_{\nu,l}(F)$ for its maximal perfect normal subgroup is a homotopy equivalence.
\end{corollary}
\begin{proof}
Standard embeddings connect every vertex to the first one. Apply the exact sequence of the loop fiber in Theorem~\ref{thm:discrete-rank}. Quillen's calculation gives $K_{2j-1}(\F_Q)$ cyclic of order $Q^j-1$ and $K_{2j}(\F_Q)=0$ for $j\ge1$ \cite{Quillen}. The rank-zero space contributes zero in degree zero. Localization at $l$ preserves the kernel and cokernel of $\nu$ on these groups since $(\nu,l)=1$. The cofiber sequence for $K(F)/\nu$ gives the same groups, including degree one since $K_0(F)=\Z$ is torsion-free. The determinant group in degree one is abelian, so its maximal perfect subgroup is trivial.
\end{proof}

Several consequences distinguish the information at a prescribed size. If $\nu$ is a power of $\operatorname{char}F$, every displayed group vanishes and the ordinary nerve is contractible. If $\nu=p$ is prime to $Q$ and $e$ is the multiplicative order of $Q$ modulo $p$, the first nonzero groups occur in degrees $2e-1$ and $2e$, both of order $p$. For $F=\F_2$, $\nu=3$, $l=5$, the ordinary matrix nerve is $2$-connected and
\[
                   H_3(X_{3,5}(\F_2);\Z)\cong\Z/3
\]
by the Hurewicz theorem. Here the determinant sees only the trivial group. More generally the reduced rational homology vanishes. Indeed the universal cover is simply connected with finite homotopy groups in every positive degree, hence rationally acyclic by the rational Hurewicz theorem. The homology spectral sequence over the finite fundamental group gives the assertion for the original nerve.

The homotopy type over the finite field is independent of the auxiliary integer among choices prime to $\nu$. For $l,l'$ compare both coefficient spectra with $K(F)[1/(ll')]$. The induced maps of rank-section spaces are isomorphisms on the kernels and cokernels above, hence weak equivalences. This gives a comparison of spaces as well as agreement of the orders of their homotopy groups. For $\nu>1$ the full zeroth space of $K(F)/\nu$ has component group $\Z/\nu$, whereas the matrix nerve is connected.

\section[Rational points, descent and primewise decomposition]{Rational points, descent and primewise decomposition}\label{sec:point-comparison}

Let $F=\F_Q$ be a finite extension of the base field $k=\F_q$, let $\bar F$ be an algebraic closure, and let $\Phi$ act on matrices by raising their entries to the $Q$-th power. Fix a prime $p\nmid Ql$. Apply Theorem~\ref{thm:evaluation} to the split matrices over $F$, using the size-$p$ vertex as basepoint. We obtain the rational-point map
\begin{equation}\label{eq:points-map}
             \gamma_F:X_{p,l}(F)\longrightarrow\LAB(F).
\end{equation}
Suppose $Q=q^a$. Over $\bar k$ the scheme $\base F$ is a transitive set of $a$ points, cyclically permuted by arithmetic Frobenius. Evaluation at the chosen embedding of $F$ into $\bar k$ identifies the homotopy fixed points of the mapping space out of this set with homotopy fixed points for its stabilizer $a\Z$. Indeed the set is $\Z/a\Z$ and the assertion is the induction--restriction adjunction. Applied to the finite stages of \eqref{eq:cyclic-source}, it identifies the descent datum of an $F$-rational chain with the path given by entrywise equality under $\Phi$. In the coefficient model this path is transported by the specified Frobenius homotopy of Theorem~\ref{thm:compar}. This describes the map on the whole tower. Proposition~\ref{prop:first-stage} and Corollary~\ref{cor:degree-one} identify its effect on fundamental groups. The following theorem treats all degrees.

\begin{theorem}[Finite-field comparison]\label{thm:points}
The rational-point map \eqref{eq:points-map} is a weak equivalence. More precisely, there are based weak equivalences
\[
 X_{p,l}(F)\ \longrightarrow\ X_{p,l}(\bar F)^{h\Phi}\
 \longrightarrow\ \bigl(\holim\,\Pi_p(N\catE_{p,l,\bar F})\bigr)^{h\Phi}
 \ \simeq\ \LAB(F).
\]
The equivalences preserve the distinguished matrix section and commute with restriction to finite extensions. Forgetting the section gives a natural homotopy-commutative square
\begin{equation}\label{eq:points-units}
\begin{matrix}
 X_{p,l}(F)&\xrightarrow{\ \gamma_F\ }&\LAB(F)\\
 \big\downarrow{\scriptstyle\operatorname{pr}\circ\alpha_F}&&
 \big\downarrow{\scriptstyle P_F}\\
 BU(R_F)&\xrightarrow{\ \beta_F\ }&\UnitTw(F)\simeq BU(R)^{h\psi^Q}.
\end{matrix}
\end{equation}
Here $\alpha_F$ is the equivalence of Theorem~\ref{thm:discrete-rank} and $P_F$ is the map of Proposition~\ref{prop:continuous-units}. The lower arrow is scalar extension with its descent data, followed by geometric evaluation on units. Explicitly it is the composite
\[
 BU(R_F)\longrightarrow BU(R_{\bar F})^{h\Phi}
             \xrightarrow{\ (BU(\epsilon))^{h\Phi}\ } BU(R)^{h\psi^Q},
 \qquad \epsilon:R_{\bar F}=K(\bar F)[1/l]\longrightarrow R .
\]
\end{theorem}

There are two comparisons here. The first takes fixed matrices to homotopy fixed points of the discrete geometric nerve. The second realizes geometric points in the étale topology. The proofs use different properties of finite fields.

\begin{lemma}[Descent of the rank-zero space]\label{lem:point-descent}
With $T$ as in Section~\ref{sec:finite-nerve}, extension of scalars induces an equivalence
\[
                          T_F\ \xrightarrow{\ \simeq\ }\ T_{\bar F}^{h\Phi}.
\]
\end{lemma}
\begin{proof}
Use the homotopy equalizer for the cyclic operator $\Phi$. In positive degrees algebraic $K$-theory commutes with the filtered union of finite subfields. Quillen's finite-field theorem, including its restriction and Frobenius formulas, gives
\[
 K_{2j}(\bar F)=0,\qquad
 K_{2j-1}(\bar F)\cong
    \bigoplus_{\lambda\ne\operatorname{char} F}\Q_\lambda/\Z_\lambda
       \quad(j\ge1).
\]
On the latter group $\Phi$ acts as multiplication by $Q^j$. Restriction from $K_{2j-1}(F)$ identifies its image with the $\Phi$-invariants \cite{Quillen}, \cite[Ch.~IV, Cor.~1.13 and Ch.~VI, \S1]{Weibel}. These descriptions are compatible with localization at $l$, which removes the summands at primes dividing $l$. Multiplication by the nonzero integer $Q^j-1$ is surjective on each remaining divisible summand. Consequently the cokernel of $\Phi-1$ on every positive homotopy group of $T_{\bar F}$ vanishes. The homotopy equalizer sequence identifies the homotopy groups of $T_{\bar F}^{h\Phi}$ with the invariants in every positive degree. It also gives connectedness, using surjectivity in degree one. The map from $T_F$ induces the restriction map to those invariants. This proves the lemma.
\end{proof}

\begin{lemma}[Geometric points of the matrix nerve]\label{lem:point-geometry}
The evaluation of geometric points defines a Frobenius-equivariant map
\[
 b:X_{p,l}(\bar F)\longrightarrow \holim\,\Pi_p(N\catE_{p,l,\bar F}).
\]
It is a weak equivalence of underlying spaces.
\end{lemma}
\begin{proof}
First we show that $b$ induces a mod-$p$ homology isomorphism. We describe the resolution used to check this, since the analogous assertion for the set of points of a single arrow scheme would give an incorrect argument.

Work at a fixed horizontal string of labels $n_0\le\cdots\le n_r$. Put $d_i=pl^{n_i}$ and $t_i=l^{n_i-n_{i-1}}$ for $i\ge1$. Allow a linear change of frame at every vertex, as in the double nerve in Lemma~\ref{lem:discrete-bar}. The group $\prod_{i=0}^r\GL_{d_i}$ acts on the scheme of strings. The standard string has stabilizer
\[
             H=\GL_{d_0}\times\prod_{i=1}^r\GL_{t_i}.
\]
Indeed a stabilizing tuple has $g_i=g_{i-1}\otimes h_i$ recursively, with $h_i$ uniquely determined. Every string becomes the standard one on choosing frames for its multiplicity bundles, by Lemma~\ref{lem:mult}. These frames exist Zariski locally, and over $\bar F$ they exist on every individual string. Thus the vertical action groupoid of strings over $\bar F$-points is equivalent to the one-object groupoid $H(\bar F)$. On the scheme side the vertical quotient stack is equivalently $BH$. To see the assertion on realization, the orbit map onto the scheme of strings is an $H$-torsor with local sections. Its \v Cech nerve resolves the scheme in the étale topology. Applying this resolution to the action groupoid identifies its realized shape with that of the simplicial classifying scheme $BH$. These identifications use the same standard string on the two sides.

It follows that the comparison in a horizontal degree is tested on the canonical points map from $BH(\bar F)$ to the geometric étale model of $BH$. The theorem of Friedlander and Mislin applies here. For a connected reductive group over the algebraic closure of a finite field, evaluation of points induces an isomorphism from étale cohomology of its classifying scheme to the cohomology of its discrete group of points with finite coefficients of order prime to the characteristic \cite[Thm.~1.4 and Prop.~2.3]{FM}. The displayed $H$ is a product of general linear groups and $p$ is invertible in $\bar F$. In particular this is a mod-$p$ equivalence. The standard-string argument is only used to check each degree. The map between the original diagrams is evaluation of points, so it respects all faces and degeneracies without a choice of frames.

For precision, the extra vertical direction can also be removed on the scheme side. In a fixed vertical degree evaluate a column of linear frame changes in its first row. The constant-column inclusion is inverse up to a natural isomorphism of horizontal categories. This isomorphism is given by the successive products of the frame changes. All its entries, including inverses, are regular on the indicated general linear groups. It therefore gives simplicial homotopies after applying shape and horizontal realization. The double realization agrees with the original matrix nerve on each side. Mod-$p$ cohomology is computed by mapping into $K(\F_p,i)$, so degreewise comparisons pass to the derived realization, also for the coproduct over labels. On the geometric side one can either test the pro-space this way or use the ordinary model of Lemma~\ref{lem:ring} and Corollary~\ref{cor:underlying}. The materialized geometric nerve is $Z$, whose completion recovers that pro-space. This proves the mod-$p$ assertion for $b$.

To pass to spaces, apply the loop formula of Theorem~\ref{thm:discrete-rank} to $\bar F$. The groups in the proof of Lemma~\ref{lem:point-descent} are divisible in positive odd degrees and zero in positive even degrees. Their $p$-torsion in odd degrees has order $p$. Thus $X_{p,l}(\bar F)$ is simply connected, with $\Z/p$ in each positive even degree and zero in odd degrees. It is $p$-complete by its Postnikov tower, as in Lemma~\ref{lem:orbit}. The geometric target has the same completeness and simple connectivity. A mod-$p$ equivalence between these spaces is a weak equivalence. Finally the points map commutes with $\Phi$ on matrices and on their evaluations. This proves the equivariant comparison for the specified operator.
\end{proof}

\begin{proof}[Proof of Theorem~\ref{thm:points}]
For the first arrow, an $F$-rational embedding is fixed entry by entry, so a rational string supplies a homotopy fixed string with the constant path. This gives the map out of the ordinary nerve without any interchange of realization and fixed points. The basepoint is the standard $p$-dimensional object. Under the natural map of Theorem~\ref{thm:discrete-rank}, extension of scalars takes its multiplicity and evaluation to the corresponding pair over $\bar F$. The loop description is natural as well, since Frobenius commutes with additive translations and fixes the ranks $1$ and $p$. Consequently the loop of the first arrow is identified with the natural map
\[
 \fib(p:T_F\to T_F)\ \longrightarrow\
 \fib(p:T_{\bar F}\to T_{\bar F})^{h\Phi}.
\]
It is an equivalence by Lemma~\ref{lem:point-descent}, since homotopy equalizers commute with homotopy fibers. The source of the first arrow is connected, and its target is connected because $X_{p,l}(\bar F)$ is simply connected. This proves the first equivalence.

Lemma~\ref{lem:point-geometry} gives the second equivalence by taking homotopy fixed points. The last identification is Theorems~\ref{thm:compar} and~\ref{thm:field}, with $Q$ the order of $F$. Lemma~\ref{lem:cyclic} justifies passage from the chosen Frobenius to continuous Galois sections in the completed theory. Extension of the finite field replaces $\Phi$ by a power and restricts descent data along the corresponding subgroup. On matrices this is precisely extension of scalars.

For the lower arrow of \eqref{eq:points-units}, an $F$-vector space extends to a $\bar F$-vector space with its canonical Frobenius descent isomorphism. This construction respects direct sum, tensor product and their isomorphisms. Applying $K$-theory, localization and the rank-one unit delooping gives the first map defining $\beta_F$. For the second, evaluate matrices with entries in $\bar F$ in the geometric coefficient groupoid of Lemma~\ref{lem:ring}. In rank $d$ this is the map from $B(\GL_d(\bar F)^{\disc})$ to $B J_{\bar F}(\GL_d)$. It commutes with block sum, tensor product and the permutation matrices giving their coherences. Additive group completion therefore gives a ring map from $K(\bar F)$ to the geometric connective coefficient ring. Composing with completion and Bott inversion as in Lemma~\ref{lem:ring} gives a map to $R$. Since $l$ is a unit in $\pi_0 R$, this map factors through $R_{\bar F}$ as $\epsilon$. Evaluation intertwines entrywise Frobenius with the geometric operator, identified there with $\psi^Q$. It thus induces the indicated map of homotopy equalizers of unit deloopings.

\emph{Comparison on the same strings.}
For a ring spectrum $S$ in this argument write $P_S:\PP_p(S)\to BU(S)$ for the projection. Extension of scalars with descent data and the map $\epsilon$ give a composite of pointed arrows
\[
 P_{R_F}\longrightarrow (P_{R_{\bar F}})^{h\Phi}
            \longrightarrow (P_R)^{h\psi^Q},
\]
where the homotopy equalizers are taken at both ends of each arrow. Its map on the bases is $\beta_F$. We check that its map on total spaces, precomposed with $\alpha_F$, is the rational-point map \eqref{eq:points-map}.

Use the resolution of Proposition~\ref{prop:frames} on $F$-points. At a fixed string of labels with $d_i=pl^{n_i}$ and $t_i=l^{n_i-n_{i-1}}$, the vertical degree $s$ consists of
\[
           \prod_{i=1}^{r}
            \bigl(\GL_{d_i}(F)\times\GL_{t_i}(F)^s\bigr).
\]
Above each embedding the set of frames is nonempty and its pair groupoid is contractible. The augmentation thus becomes an equivalence after realization. These framed strings map to the decorated strings of Lemma~\ref{lem:discrete-bar} by using their evaluation matrices, and to the geometric resolution by evaluating the same matrices in $J_{\bar F}$. In the first description the vertex spaces are fixed and a change of multiplicity frame supplies the intertwiner of evaluations. Forgetting the decorations recovers the constant-column inclusion of that lemma.

Both routes send a frame $B$ of $f:n\to m$ to the unit $l^{-(m-n)}[W_f]$ with the path given by $e_f$. The paths agree as part of the diagrams. In fact the maps of matrices preserve the inner face $C(B\otimes I)$, the change $h\otimes k$ of its frame, the unit matrices and the outer faces. The standard-string inclusion of Proposition~\ref{prop:rankcheck} and the inclusions used for rank transport in \eqref{eq:ranktransport} and \eqref{eq:rank-orbit} are natural for these maps. We may invert these equivalences in the diagram. This identifies the two constructions on the resolved strings, both before and after projection. Every operation commutes with the entrywise Frobenius, and the same coefficient homotopy to $\psi^Q$ is used on both routes. The stabilizer description preceding the theorem now identifies the descent paths. Realizing and using Proposition~\ref{prop:continuous-units} gives the claimed homotopy of \eqref{eq:points-units}.
\end{proof}

\begin{corollary}[Completion after forgetting the section]\label{cor:unit-completion}
For $F=\F_Q$ and $p\nmid Ql$, the lower map $\beta_F$ of \eqref{eq:points-units} exhibits $\UnitTw(F)$ as the $p$-completion of $BU(R_F)$. In degree $2j$, $j\ge1$, it induces a surjection whose kernel is the full prime-to-$p$ subgroup of $K_{2j-1}(F)[1/l]$. Thus the comparison of the two projections to spaces of twists is an equivalence of arrows after objectwise $p$-completion.
\end{corollary}
\begin{proof}
Put $A_j=K_{2j-1}(F)[1/l]$ and $D_j=\Z_p/(Q^j-1)\Z_p$. Quillen's calculation and Proposition~\ref{prop:continuous-units} give
\[
   \pi_{2j}BU(R_F)=A_j,\qquad
   \pi_{2j}\UnitTw(F)=D_j .
\]
Indeed $\pi_{2j+1}BU(R)=\Z_p$ with operator $Q^j$, and multiplication by $Q^j-1$ on this group is injective. The two spaces of twists are simply connected and their odd homotopy groups vanish. The cyclic groups $A_j$ and $D_j$ have the same $p$-primary order. To identify the actual map it remains to show that it detects the elements killed by $p$.

For the left projection of \eqref{eq:points-units}, the homotopy fiber over the trivial twist is $Y_p(R_F)$. Its even positive groups vanish, and the boundary from $A_j$ to its $(2j-1)$-st homotopy group is multiplication by $p$ by the orbit formula. Thus projection identifies $\pi_{2j}X_{p,l}(F)$ with $A_j[p]$. For the right projection take the homotopy equalizer of the geometric fiber sequence. Its fiber is $Y_p(R)^{h\psi^Q}$, which by additive translation has zero positive even groups and group $D_j$ in degree $2j-1$. The boundary is again multiplication by $p$, since the orbit map is equivariantly the additive $p$-map after translating ranks. Consequently the right projection identifies $\pi_{2j}\LAB(F)$ with $D_j[p]$.

By Theorem~\ref{thm:points} the upper arrow is an equivalence, so commutativity of the square shows that $(\beta_F)_*$ induces an isomorphism $A_j[p]\to D_j[p]$. Any nonzero kernel on the $p$-primary subgroup of $A_j$ would contain an element of order $p$. Hence the map is injective on that subgroup, and equality of orders makes it an isomorphism onto $D_j$. The prime-to-$p$ subgroup maps to zero.

Both spaces are simply connected with finite homotopy groups in each degree. The target is $p$-complete by its Postnikov tower. For clarity, the homotopy fiber of $\beta_F$ is connected and simply connected by surjectivity on $\pi_2$, and its positive homotopy groups are finite of order prime to $p$. Each of its Postnikov stages is mod-$p$ acyclic in positive degrees, by the corresponding assertion for Eilenberg--Mac Lane spaces and the Serre spectral sequence. In any fixed homological degree a sufficiently high stage computes the homology of the fiber. Thus $\beta_F$ is a mod-$p$ equivalence and realizes $p$-completion \cite[Prop.~2.11]{BH}. The upper horizontal map already is an equivalence. Completing all four entries of \eqref{eq:points-units} therefore gives equivalences on total spaces and on bases, as asserted.
\end{proof}

\begin{example}[The unit targets in the comparison square]\label{ex:targets}
Take $F=\F_7$, $p=3$ and $l=5$ as in Example~\ref{ex:restriction}. The lower left corner of \eqref{eq:points-units} has
\[
      \pi_2 BU(R_F)=K_1(\F_7)[1/5]\cong\Z/6 .
\]
In the lower right corner, $\pi_2 B=0$ and $\Phi$ acts by $7$ on $\pi_3 B=\Z_3$. The homotopy equalizer sequence gives
\[
     \pi_2\UnitTw(\F_7)=\Z_3/(7-1)\Z_3\cong\Z/3 .
\]
Corollary~\ref{cor:unit-completion} says precisely what happens to a class. In degree two $\beta_F$ kills the subgroup of order two and carries the subgroup of order three isomorphically to the target. On the spaces of pairs $\gamma_F$ is already an equivalence.

The order-$p$ test also detects higher powers of $p$. For $Q=19$, $l=5$ and $p=3$, the map in degree two is the reduction $\Z/18\to\Z/9$ for suitable generators. Its restriction to the subgroup of order three forces an isomorphism on the entire subgroup of order nine. For $Q=17$, $l=3$ and $p=2$, the two degree-two groups have order sixteen. Injectivity on the subgroup of order two again suffices.
\end{example}

At $\base F$ the single coherent component therefore has a model built entirely from split matrices with entries in $F$, including its higher automorphisms. In particular the class in $H_3(X_{3,5}(\F_2);\Z)$ above is present in the ordinary nerve before étale realization. Theorem~\ref{thm:points} uses two properties of fields. A multiplicity module has a global frame over a field, and Frobenius descent for the rank-zero coefficient space uses Quillen's calculation. Over a curve, components can already depend on its Picard group (Section~\ref{sec:curves}). Over a ring of integers, Theorem~\ref{thm:integralloops} supplies the determinant comparison available here.

\subsection*{A second proof by descent of the coefficient spectra}

There is a separate way to identify $\beta_F$. It uses the coefficient map $\epsilon$ constructed above, independently of the comparison of the two matrix nerves and of the commutativity of \eqref{eq:points-units}. The issue is that $\epsilon$ induces zero on all positive homotopy groups before descent. Indeed the source is concentrated in positive odd degrees above rank and the target in even degrees. Reduction modulo $p$ retains the information needed for descent.

For any of the ring spectra under consideration put
\[
    \Wadd(S)=\tau_{\ge1}S,\qquad
    \Wmult(S)=\tau_{\ge1}\glone(S).
\]
Their zeroth spaces are $Y_0(S)$ and $U(S)$ respectively. Their positive homotopy groups are naturally isomorphic, but the infinite loop operations used in the two definitions are different.

\begin{proposition}[Completion on the positive covers]\label{prop:coefficient-descent}
For either $W=\Wadd$ or $W=\Wmult$, scalar extension with descent data gives the first equivalence in
\begin{equation}\label{eq:pos-descent}
 W(R_F)\ \xrightarrow{\ \simeq\ }\ W(R_{\bar F})^{h\Phi}
           \xrightarrow{\ W(\epsilon)^{h\Phi}\ } W(R)^{h\psi^Q}.
\end{equation}
The composite exhibits its target as the derived $p$-completion of $W(R_F)$. In the multiplicative case suspension followed by $\Omega^\infty$ gives the comparison $\beta_F$.
\end{proposition}
\begin{proof}
\emph{Evaluation on the rank-zero component.}
First we prove that the actual evaluation map
\begin{equation}\label{eq:geo-zero}
                 Y_0(R_{\bar F})\longrightarrow Y_0(R)
\end{equation}
is a mod-$p$ homology equivalence. In each rank $d$ the map
\[
        B(\GL_d(\bar F)^{\disc})\longrightarrow B J_{\bar F}(\GL_d)
\]
is a mod-$p$ equivalence by Friedlander--Mislin \cite[Prop.~2.3]{FM}. Their assertion for the classifying scheme applies to this target because the bar of $J_{\bar F}(\GL_d)$ has the same pro-$p$ completion as the classifying scheme. In each bar degree this follows from the product and completion comparisons of Lemma~\ref{lem:ring}, and testing on finite targets passes the assertion to realization.

The maps commute with addition of a trivial line. Take telescopes under this operation and use the natural homology group-completion theorem \cite{McDS}. More explicitly, on the component of virtual rank zero the term of rank $d$ is translated by $-d$ in the additive group completion. On the discrete side the resulting component is $Y_0(K(\bar F))$, since short exact sequences of vector spaces split. On the geometric side it maps by an equivalence to $Y_0(R)$. Indeed Lemma~\ref{lem:ring} computes the positive homotopy groups before spectrum completion as $\Z_p$ in even degrees and zero in odd degrees, and the map to the completed connective spectrum is an isomorphism in these degrees. Bott inversion preserves these nonnegative groups.

It remains to invert $l$ on the discrete side. In the mod-$p$ homology of a connected additive infinite loop space, let $I$ be the augmentation ideal for the Pontryagin product. The $l$-fold sum acts by $l$ on $I/I^2$, by expanding the iterated diagonal and retaining the terms with only one positive-degree factor. Since this sum is an $H$-map, it acts by $l^b$ on $I^b/I^{b+1}$. In each degree the filtration is finite and $p\nmid l$, so the sum induces a homology isomorphism. The zero component after localization is modeled by the telescope under the $l$-fold sum, since the rank maps on $\Z$ are injective and homotopy groups commute with this telescope. Thus localization gives a mod-$p$ equivalence on zero components. The factorization defining $\epsilon$ proves \eqref{eq:geo-zero} by two-out-of-three.

\emph{Passage to spectra.}
Translation by $-1$ gives a natural equivalence of underlying spaces $U(S)\simeq Y_0(S)$ for the unital maps in question. Thus $U(\epsilon)$ also induces an isomorphism on mod-$p$ homology. We use its multiplicative infinite loop structure, supplied by the ring map. No compatibility of translation with the two infinite loop structures is required.

For either $W$, the map $\Omega^\infty W(\epsilon)$ is now a mod-$p$ homology equivalence. Iterating the bar construction gives the same conclusion on all successive deloopings. Indeed products preserve these homology equivalences by the K\"unneth formula over $\F_p$, and the realization spectral sequence gives the conclusion at each step. Passing to stable homology shows that $H\F_p\wedge W(\epsilon)$ is an equivalence.

Write $C$ for the cofiber of $W(\epsilon)$ and $C/p$ for the cofiber of $p$ on $C$. Both are bounded below. If $C/p$ had a lowest nonzero homotopy group $A$, then $p^2 A=0$ by the cofiber sequence, since $A$ is an extension of two groups killed by $p$. Hence $A/pA\ne0$. The bottom-degree stable Hurewicz isomorphism and universal coefficients would give nonzero mod-$p$ homology of $C/p$, contradicting $H\F_p\wedge C\simeq0$. Therefore
\[
                 W(R_{\bar F})/p\ \xrightarrow{\simeq}\ W(R)/p .
\]
The boundedness argument is applied to the positive covers, including on the periodic side.

\emph{Frobenius descent.}
Over $\bar F$ the positive even groups of $W(R_{\bar F})$ vanish and
\[
         \pi_{2j-1}W(R_{\bar F})=
         \bigoplus_{\substack{\lambda\ {\rm prime}\\\lambda\nmid Ql}}
                     \Q_\lambda/\Z_\lambda
             \qquad(j\ge1).
\]
The operator $\Phi-1$ on this group is multiplication by $Q^j-1$. It is surjective, and scalar extension identifies $K_{2j-1}(F)[1/l]$ with its kernel by Quillen's restriction formula \cite{Quillen,Weibel}. Taking the fiber of $\Phi-1$ gives the first equivalence of \eqref{eq:pos-descent}. Surjectivity on $\pi_1$ ensures that degree zero vanishes as well. There are no negative groups.

The homotopy fixed points of a cyclic operator $u$ on spectra are the fiber of $u-1$. Reduction modulo $p$ is exact and hence commutes with this finite limit. It follows that the composite of \eqref{eq:pos-descent} becomes an equivalence modulo $p$, and then modulo every $p^v$ by the cofiber sequences for successive powers. Its target has finite $p$-primary groups $\Z_p/(Q^j-1)\Z_p$ in degrees $2j-1$ and zero groups elsewhere. It is derived $p$-complete. To see the completion explicitly, for any spectrum $T$ with finite homotopy groups in each degree use
\[
  0\longrightarrow \pi_iT/p^v\longrightarrow\pi_i(T/p^v)
      \longrightarrow (\pi_{i-1}T)[p^v]\longrightarrow0 .
\]
The transition on the last term is multiplication by $p$, so its limit is zero. All these systems have finite terms and vanishing $\lim^1$. Thus $\holim_v T/p^v$ has the $p$-primary subgroups of $\pi_*T$, with the canonical projection on groups. Apply this to both ends of \eqref{eq:pos-descent} and pass to the limit.

Finally $\Omega^\infty\Sigma\Wmult(S)\simeq BU(S)$. Suspension is an equivalence of spectra and $\Omega^\infty$ preserves limits, so the resulting map is exactly $\beta_F$ with its given descent data.
\end{proof}

This proves the assertion of Corollary~\ref{cor:unit-completion} about $\beta_F$ independently of the square. The spectrum calculation identifies its effect in every degree, and the simply connected homotopy fiber is mod-$p$ acyclic by the argument of that corollary.

The additive case gives another check on the total spaces. Let $T=\Wadd(R_F)$ and $T'=\Wadd(R)^{h\psi^Q}$. By the comparison on framed strings, looping $\gamma_F$ and translating the rank components identifies the resulting map with the one induced by $T\to T'$ on the fibers of multiplication by $p$. Here we use that cyclic homotopy fixed points commute with pointed fibers. For a spectrum $V$ the fiber of $p$ on $V$ is $\Sigma^{-1}(V/p)$. Hence the map in question is
\[
           \Omega^\infty\Sigma^{-1}(T/p)
                \ \longrightarrow\ \Omega^\infty\Sigma^{-1}(T'/p).
\]
It is an equivalence by Proposition~\ref{prop:coefficient-descent}. Since both spaces of pairs are connected, this recovers the equivalence on total spaces as well.

\newpage
\subsection*{The primewise decomposition}

Keep $F=\F_Q$ and $l$ fixed. For each prime $r\nmid Ql$ let $\beta_{F,r}$ be the comparison on twists in \eqref{eq:points-units} at rank $r$ with coefficients $\KU^\wedge_r$. Its source always uses the identity component of the units of $R_F$.

\begin{theorem}[Primewise decomposition of twists]\label{thm:primewise}
The product of the comparison maps is a natural weak equivalence
\begin{equation}\label{eq:primewise}
     BU(K(F)[1/l])\ \xrightarrow{\ \prod_r\beta_{F,r}\ }\
        \prod_{\substack{r\ {\rm prime}\\r\nmid Ql}}\TwAt{r}(F).
\end{equation}
Fix a prime $p\nmid Ql$. Under \eqref{eq:primewise} on the base and $\gamma_F$ on the total space, the projection from pairs of rank $p$ becomes
\begin{equation}\label{eq:projection-product}
 \LAB(F)\ \xrightarrow{\ (P_F,*)\ }\
        \UnitTw(F)\ \times\
        \prod_{\substack{r\ {\rm prime}\\r\nmid Ql,\ r\ne p}}\TwAt{r}(F).
\end{equation}
The components away from $p$ have a contractible space of based nullhomotopies.
\end{theorem}
\begin{proof}
For $j\ge1$ the degree-$2j$ group of the source of \eqref{eq:primewise} is $A_j=K_{2j-1}(F)[1/l]$. It is cyclic of order the largest divisor of $Q^j-1$ prime to $l$. Every prime dividing this order is prime to $Ql$. By Corollary~\ref{cor:unit-completion}, $(\beta_{F,r})_*$ carries the $r$-primary subgroup isomorphically to $\Z_r/(Q^j-1)\Z_r$ and kills the other primary subgroups. Only finitely many factors contribute in any fixed degree. Thus the product map induces the primary decomposition of $A_j$ without choosing generators. The odd homotopy groups vanish and both sides are connected. This proves \eqref{eq:primewise}. Naturality for finite extensions follows from the scalar extension and restriction maps of Theorem~\ref{thm:points} at each prime.

Set $X=X_{p,l}(F)$ and take $r\ne p$. The positive homotopy groups of $X$ are finite $p$-groups by Corollary~\ref{cor:finite-discrete}. The universal cover of $X$ is therefore mod-$r$ acyclic in positive degrees. Indeed its simply connected Postnikov stages have this property by the Serre spectral sequence, and a sufficiently high stage computes each fixed homology group. Since $\pi_1 X$ is a finite $p$-group, its positive mod-$r$ homology also vanishes. The spectral sequence for the universal cover gives $\widetilde H_*(X,\F_r)=0$.

For $r\nmid Ql$ the space $\TwAt{r}(F)$ is simply connected with finite $r$-primary homotopy groups. If also $r\ne p$, every finite abelian $r$-group $A$ satisfies $\widetilde H^*(X,A)=0$ by filtering $A$ with successive quotients $\F_r$. Hence $\Map_*(X,K(A,m))$ is contractible for $m\ge1$. Applying pointed mapping spaces to the Postnikov tower of the twist space and taking the limit gives
\[
                    \Map_*(X,\TwAt{r}(F))\simeq *.
\]
This proves the assertion about the components away from $p$, including their based nullhomotopies. At $p$ the homotopy of \eqref{eq:points-units} identifies the component with $P_F\gamma_F$. This yields \eqref{eq:projection-product}.
\end{proof}

The decomposition of the base also holds on spectra. Put $E(S)=\Sigma\Wmult(S)$. The product of the suspended composites of \eqref{eq:pos-descent} for $\Wmult$ is an equivalence
\[
 E(R_F)\ \xrightarrow{\simeq}\
 \prod_{\substack{r\ {\rm prime}\\ r\nmid Ql}}
           E(\KU^\wedge_r)^{h\psi^Q}.
\]
Indeed the proof on homotopy groups is identical, and the spectra have zero groups in nonpositive degrees. This gives \eqref{eq:primewise} with its multiplicative infinite loop structures. The description of the projection of pairs in \eqref{eq:projection-product} is a statement about pointed spaces.

\begin{remark}[The uncompleted square]\label{rem:uncompleted}
Write $C_{p,l}(F)$ for the product of factors with $r\ne p$ in \eqref{eq:projection-product}. Under \eqref{eq:primewise}, the map $\beta_F$ is projection onto the $p$-factor. Consequently the homotopy pullback of the lower and right arrows in \eqref{eq:points-units} is equivalent to $\LAB(F)\times C_{p,l}(F)$. The extra factor is noncontractible. Indeed choose a prime $r\nmid Qlp$ and take $j$ equal to the order of $Q$ modulo $r$. The $r$-factor has nonzero $\pi_{2j}$. Since $\gamma_F$ is an equivalence, the square before completion cannot be homotopy cartesian. This explains the qualification about objectwise completion in Corollary~\ref{cor:unit-completion}.
\end{remark}

\begin{example}[The prime factors over $\F_7$]\label{ex:primewise}
Return to Example~\ref{ex:targets}. For $F=\F_7$ and $l=5$, put $B_F=BU(K(F)[1/5])$. The table gives the first three nonzero groups in \eqref{eq:primewise}. The last three columns list $\pi_{2j}\TwAt{r}(F)$ at the indicated primes. All other factors vanish in these degrees.
\[
 \renewcommand{\arraystretch}{1.2}
 \begin{array}{c@{\qquad}c@{\qquad}ccc}
    2j & \pi_{2j}B_F & r=2 & r=3 & r=19\\ \hline
    2 & \Z/6   & \Z/2  & \Z/3 & 0\\
    4 & \Z/48  & \Z/16 & \Z/3 & 0\\
    6 & \Z/342 & \Z/2  & \Z/9 & \Z/19
 \end{array}
\]
Indeed $7^3-1=2\cdot3^2\cdot19$. The factor at $19$ first appears in degree six. For rank three the projection from pairs in this degree has image the subgroup of order three in the $\Z/9$ factor, by the boundary computation in Corollary~\ref{cor:unit-completion}. The comparison $\beta_{F,3}$ on twists carries the entire subgroup of order nine isomorphically to this factor. Thus the group seen by a prescribed section can be strictly smaller than the primary group recovered by completion.
\end{example}

\section{Cyclotomic integer rings and irregular primes}\label{sec:cyclo}
For an odd prime $p$ put $\Lambda=\Z[\zeta_p]$ and set $\nu=p$. The primary section space $\mathcal D_p(\Lambda)$ is defined over the full ring of integers, including the prime above $p$. Its objects and loops involve different terms in the same Kummer sequence,
\begin{align}
 0&\longrightarrow\Lambda^\times/(\Lambda^\times)^p
    \longrightarrow H^1_{\fl}(\Lambda,\mu_p)
    \longrightarrow\Pic(\Lambda)[p]\longrightarrow0,\label{eq:kum-one}\\
 0&\longrightarrow\Pic(\Lambda)/p\Pic(\Lambda)
    \longrightarrow H^2_{\fl}(\Lambda,\mu_p)
    \longrightarrow\Br'(\Lambda)[p]\longrightarrow0.\label{eq:kum-two}
\end{align}
Here $\Br'$ denotes the torsion subgroup of cohomological $H^2(\Gm)$. The first sequence uses the kernel of multiplication by $p$ on the Picard group and the second uses its cokernel.

Write
\[
   \mathsf{Cl}=\Pic(\Lambda),\qquad d=\dim_{\F_p}(\mathsf{Cl}/p\mathsf{Cl}).
\]
Here $\mathsf{Cl}$ is a finite ideal class group. Its $p$-torsion $\mathsf{Cl}[p]$ has dimension $d$ as well, by the classification of finite abelian groups. In general the natural map $\mathsf{Cl}[p]\to \mathsf{Cl}/p\mathsf{Cl}$ need not be an isomorphism. For a cyclic group of order $p^2$ it is zero.

\begin{theorem}\label{thm:cyclo}
Fix any $l\ge2$ coprime to $p$. The primary object classes on $\base \Lambda$ are naturally $\mathsf{Cl}/p\mathsf{Cl}$. Every class is represented by an algebra $\End_\Lambda(\Lambda^{p-1}\oplus I)$, and these representatives classify all degree-$p$ Azumaya algebras on $\Lambda$ up to algebra isomorphism. The primary loop group fits into the natural exact sequence
\[
 0\longrightarrow \Lambda^\times/(\Lambda^\times)^p\longrightarrow
 \pi_1 B\catC^{\disc}_{p,l}(\Lambda)\longrightarrow \mathsf{Cl}[p]\longrightarrow0.
\]
Its dimension over $\F_p$ is $(p-1)/2+d$. The second homotopy group of the \emph{primary section space} is $\mu_p(\Lambda)$. Consequently $p$ is irregular precisely when there is more than one isomorphism class of degree-$p$ Azumaya algebras on $\Lambda$, or equivalently when the displayed loop group has dimension greater than $(p-1)/2$.
\end{theorem}
\begin{proof}
Write $K=\Q(\zeta_p)$. Regularity in dimension one gives the injection $\Br'(\Lambda)\hookrightarrow\Br(K)$ and equality of the cohomological torsion and Azumaya Brauer groups \cite{CTS}. At each finite place $v$, restrict a class first to the completed local ring $\widehat\Lambda_v$. Its residue field is finite and has zero Brauer group. An Azumaya algebra over $\widehat\Lambda_v$ therefore has a split reduction. The scheme of its algebra frames is a smooth $\PGL$-torsor, so the residue-field frame lifts by henselianity. The class vanishes on $\widehat\Lambda_v$ and hence on $K_v$. All archimedean places are complex. The local-global injection for the Brauer group of $K$ now gives $\Br'(\Lambda)=0$. The flat Kummer sequence identifies $H^2_{\fl}(\Lambda,\mu_p)$ with $\mathsf{Cl}/p\mathsf{Cl}$ \cite[Tags 03PK and 040Q]{Stacks}.

Vanishing of the Brauer class means that any degree-$p$ Azumaya algebra is $\End_\Lambda(P)$ for a rank-$p$ projective $P$ (equivalently, its projective frame torsor lifts to $\GL_p$). Two lifts of isomorphic projective frame torsors differ by tensoring with an invertible module, by the central extension $\Gm\to\GL_p\to\PGL_p$. Thus their determinants differ by a $p$-th power. Conversely if $\det Q\cong(\det P)\otimes J^p$, the Steinitz classification yields $Q\cong P\otimes J$ and hence $\End(Q)\cong\End(P)$. Every determinant occurs via $\Lambda^{p-1}\oplus I$. With the chosen sign the primary class is the Kummer image of $[I]$.

In degree one the Kummer sequence and Theorem~\ref{thm:integralloops} give the stated exact sequence. The unit rank of $\Lambda$ is $(p-3)/2$ by Dirichlet's theorem. The roots of unity form a finite cyclic group containing $\mu_p$, hence contribute one further dimension modulo $p$-th powers \cite{Units}. The Kummer group is killed by $p$, so dimensions add. Formula~\eqref{eq:primary-degree} at $i=2$ gives $\mu_p(\Lambda)$. Finally $p$ is irregular precisely when $p$ divides $|\mathsf{Cl}|$, equivalently $d>0$ \cite{Cyclo}.
\end{proof}

\begin{corollary}[The first irregular prime]
For $p=37$ the primary section space has $37$ components, loop group $(\Z/37)^{19}$ at the neutral component, and second homotopy group $\mu_{37}(\Lambda)$. The loop group is also the fundamental group of the discrete embedding category.
\end{corollary}
\begin{proof}
The class number of $\Q(\zeta_{37})$ is $37$ \cite{Regular}. Hence $d=1$ in Theorem~\ref{thm:cyclo}. The free units contribute $17$ dimensions, the roots of unity contribute one, and the ideal class group contributes one. This gives $19$ for the dimension of the loop group.
\end{proof}

Choose an ideal $I$ representing a generator of this class group. The $37$ algebras $\End_\Lambda(\Lambda^{36}\oplus I^a)$, $0\le a<37$, are pairwise nonisomorphic and are locally matrix algebras everywhere. This describes objects. To see the same ideal as a loop, choose a trivialization of $I^{37}$ and a compatible isomorphism $\Lambda^{37}\otimes I\cong \Lambda^{37}$. Transporting the matrix action produces an automorphism of the standard algebra $M_{37}(\Lambda)$. Its determinant pair maps to $[I]$ in $\mathsf{Cl}[37]$, up to the common choice of sign. Changing the trivialization can change the lift by a unit class.

The distinct meanings of the two class-group terms are visible even here. Passing from an ideal to its image in $\mathsf{Cl}/p\mathsf{Cl}$ gives an object class. Lifting an element of $\mathsf{Cl}[p]$ to a loop requires a trivialization of its $p$-th power by \eqref{eq:kum-one}. The discrete nerve is connected for all these rings. The $37$ components count primary objects, and in this example also actual degree-$37$ Azumaya algebras up to isomorphism.

\begin{remark}[The Galois character at $37$]
The determinant is natural for automorphisms of $\Lambda$. Thus the ideal-class quotient of the loop group carries its usual Galois action. For $\Lambda=\Z[\zeta_{37}]$ it is one dimensional over $\F_{37}$ and carries $\omega^5$, where $\omega$ is the character on $\mu_{37}$. Indeed the class group has order $37$, and the Herbrand--Ribet criterion in \cite[Theorem~1.2.1]{Cyclo} detects $\omega^j$ in the class group modulo $37$ for odd $3\le j\le35$ by divisibility of the numerator of $\zeta(j+1-37)$. The irregular value $\zeta(-31)$ gives $j=5$. Here the natural map from $37$-torsion to the quotient modulo $37$ is an isomorphism. This application uses the cyclotomic class-group theorem as input.
\end{remark}

\section{Strict descent and higher obstructions}\label{sec:scope}
There are two separate descent problems for finite matrices. Suppose first that a fixed diagram of finite locally free Azumaya algebras and algebra embeddings is given on an \'etale cover, with ordinary isomorphisms of diagrams on overlaps satisfying the cocycle identity. Descend each underlying finite locally free module by faithfully flat descent. Its multiplication, unit, and the arrows descend as module maps by full faithfulness. Associativity, the Azumaya condition, and the embedding condition hold after descent since they can be checked after faithfully flat pullback (equivalently check the fiber multiplicities in a splitting cover). Applying the same argument to morphisms proves effectivity for this fixed-diagram descent problem \cite[Tags 023R, 05AY]{Stacks}.

There is also a comparison for a diagram whose terms live over different intersections. We state it in a form that specifies which indexing diagrams give descent.

\begin{proposition}[From strict diagrams to coherent sections]\label{prop:strict}
Let $U:I^{\mathrm{op}}\to(\mathrm{Sch}/X)$ be an augmented diagram over a $k$-scheme $X$ for which restriction is an equivalence
\begin{equation}\label{eq:index-descent}
                  \LAB(X)\longrightarrow\holim_{i\in I}\LAB(U_i).
\end{equation}
Suppose we are given Azumaya algebras $A_i$ on $U_i$ of degrees $pl^{n_i}$ and for each $i\to j$ a unital embedding $A_i|_{U_j}\to A_j$ compatible with identities and composition under pullback. These data define a point of $\LAB(X)$ up to coherent equivalence. A compatible family of embeddings between two such diagrams gives a path, and reindexing along a refinement satisfying \eqref{eq:index-descent} preserves the resulting class.
\end{proposition}
\begin{proof}
A chain $i_0\to\cdots\to i_r$ gives a string of $r$ embeddings on $U_{i_r}$ by pulling all its terms to that scheme. Apply Theorem~\ref{thm:evaluation} in its model of strings of Azumaya algebras. We get a simplex of $\LAB(U_{i_r})$, with the face omitting the final index obtained by pullback from $U_{i_{r-1}}$. Inner faces are the composites and degeneracies insert identities. These simplices and their compatibilities define a point of the totalization of the cosimplicial replacement computing the right hand side of \eqref{eq:index-descent}. The space of lifts through the equivalence is contractible. A morphism of diagrams supplies the same construction with an additional ordinal $[1]$, giving the required path. Restriction of these simplices is the construction for the refined diagram, proving the last assertion.
\end{proof}

\paragraph{Intersections of opens.}
For a finite Zariski open cover $\{U_a\}$ take $I$ to be the poset of nonempty subsets $S$ of the index set, ordered by inclusion, and put $U_S=\bigcap_{a\in S}U_a$. The colimit of the diagram of opens in sheaves is $X$. Indeed, on restriction to one member $U_a$ the map from the intersection with index $S\cup\{a\}$ to that with index $S$ is an isomorphism. The natural maps from those same intersections to $U_a$ give a homotopy between the identity of the restricted colimit and the composite through the vertex indexed by $\{a\}$. This proves the equivalence locally on the cover. This gives \eqref{eq:index-descent} and recovers the usual intersection description of a strict LAB.

\paragraph{Face diagrams of covers and hypercovers.}
Let $U_\bullet\to X$ be the \v Cech simplicial scheme of an \'etale cover or an \'etale hypercover. Theorem~\ref{thm:descent} gives \eqref{eq:index-descent} for $I=\Delta$. There is a restriction on the strict input when one specifies a single degree $pl^{n_r}$ on each nonempty $U_r$. A morphism $[r]\to[s]$ forces $n_r\le n_s$ whenever $U_s$ is nonempty, by the local multiplicity formula. In the full simplex category there are maps in both directions. Thus the degrees agree at all nonempty levels and every embedding between the resulting equal-degree algebras is an isomorphism.

To allow larger matrices on higher intersections retain all levels and face maps, including the terms with repeated factors, and use $I=\Delta_{\mathrm{inj}}$, the category of nonempty finite ordinals and order-preserving injections. The restricted diagram still satisfies \eqref{eq:index-descent}. In fact the inclusion $i:\Delta_{\mathrm{inj}}\to\Delta$ is initial for homotopy limits. For each $[n]$, the category $i\downarrow[n]$ consists of nondecreasing strings in $[n]$ with injective subsequence maps. Prepending $0$ defines a functor $T$ on it. Omitting the new initial position gives $\id\Rightarrow T$, and selecting that position gives $\operatorname{const}_{(0)}\Rightarrow T$. These natural transformations contract its nerve. The homotopy initiality criterion therefore gives
\[
 \LAB(X)\ \simeq\ \holim_{[r]\in\Delta}\LAB(U_r)
          \ \xrightarrow{\simeq}\
             \holim_{[r]\in\Delta_{\mathrm{inj}}}\LAB(U_r).
\]
Proposition~\ref{prop:strict} now applies to algebras and embeddings given only for the face diagram. For example $A_r=M_{pl^r}(\Oc_{U_r})$ with the standard amplifications for all injections is such a diagram. Already its first overlap has larger degree than its vertex. The equivalence above concerns coherent sections. It does not extend an arbitrary strict face diagram to a strict simplicial diagram.

\paragraph{Scope of the comparison.}
At a finite-field point, Theorem~\ref{thm:points} identifies the full coherent section space with the ordinary nerve of rational split matrices. Over a finite-field variety Theorem~\ref{thm:descent} glues coherent data in the groupoid completion. Theorem~\ref{thm:evaluation} assigns coherent classes to actual algebras and paths to their embeddings. Theorem~\ref{thm:curve} realizes every component over a smooth projective geometrically connected curve by a global algebra. Coherent equivalence on such a curve can identify distinct algebra bundles. On $\mathbb P^1$, for example, $\End(\Oc(p)\oplus\Oc^{p-1})$ and $M_p(\Oc)$ have the same coherent class. An algebra isomorphism would make the corresponding rank-$p$ bundles differ by tensoring with a line, which their splitting degrees exclude. Even a unital global embedding of the first algebra into a trivial matrix algebra is impossible, since its underlying bundle has a summand $\Oc(p)$, and every map from that summand to a trivial vector bundle vanishes. Producing finite algebraic concordances from coherent equivalences is a separate strictification problem.

For a higher-dimensional variety over the finite field, the obstruction to extending $a\in H^2(X,\mu_p)$ through the fourth geometric stage lies in $H^5(X,\mu_p^{\otimes2})$. It is the pullback of the Postnikov invariant. When it vanishes, lifts with a fixed identification at the lower stage form, on components, a torsor for $H^4(X,\mu_p^{\otimes2})$. Forgetting that identification allows the lower-stage automorphisms to act. Computing the invariant itself would clarify which higher lifts admit prescribed algebraic matrix representatives. Embedding obstructions in the topological setting are studied in \cite{Ershov}.

Over $\base\Z[\zeta_p]$ the established comparison goes through the flat determinant target. Theorem~\ref{thm:cyclo} gives global representatives of all primary classes, and Theorem~\ref{thm:integralloops} computes the entire fundamental group of the discrete nerve. A classification by the higher stages of a completed mixed-characteristic theory would require an integral construction and control of those stages at the prime above $p$.

\paragraph{Use of AI.} OpenAI's ChatGPT was used to develop arguments, check intermediate calculations, and assist in drafting and revising the manuscript.

\clearpage
\phantomsection
\end{document}